# Optimal Threshold Policies for Load-Sharing $k$-out-of-$n$ Systems with State-Dependent Deterioration and Imperfect repair

**Running title:** Maintenance of Load-Sharing $k$-out-of-$n$ Systems

Maryam Arabzadeh Jamali [1] and Hoang Pham [1]

[1] Department of Industrial and Systems Engineering, Rutgers University, Piscataway NJ 08855, USA

* Correspondence: ma1319@rutgers.edu

## Abstract

Redundant systems such as wind farms, parallel pump stations and power feeder networks must deliver a contracted output with units that share the load. When a unit fails, the survivors carry more load and deteriorate faster, while degraded units stay in service at reduced output. Operators must therefore decide when to dispatch a maintenance crew, balancing setup and repair costs against output shortfall and accelerating deterioration, knowing that repairs are often imperfect. Existing maintenance models for $k$-out-of-$n$ systems typically assume binary component states or independent components, omit production shortfall, or assume perfect repair, so none addresses these requirements jointly. This paper develops a condition-based maintenance framework for load-sharing $k$-out-of-$n$ systems whose components degrade gradually or fail abruptly. The system is modeled as a bivariate continuous-time Markov chain of failed and degraded component counts, with power-law load-sharing acceleration and a production-shortfall cost. For threshold policies that trigger maintenance at a given number of failures, first-passage analysis and renewal–reward theory give the exact long-run cost rate, and a Markov renewal formulation extends the analysis to imperfect repair. We characterize unimodality of the cost rate through a marginal-cost optimality rule. A 30-turbine wind farm case study shows that ignoring load sharing underestimates the cost rate by about 21%, that the optimal threshold policy costs 1.6% less than the best periodic policy, and that imperfect repair leaving 40% of maintained turbines degraded raises the minimum cost rate by 39%. The framework supports exact, tractable maintenance planning for load-sharing systems with production demand.

## 1. Introduction

Many engineering systems must deliver a contracted output using a redundant set of identical units operating in parallel. A wind farm sells electricity under a power purchase agreement (PPA) that specifies a delivery level and penalizes shortfalls. A municipal pump station must maintain target flow and pressure, a power feeder network must carry peak load, and a data center must meet service-level agreements. Such systems are naturally modeled as $k$-out-of-$n$ systems, which remain functional while at least $k$ of their $n$ units are non-failed. This structure includes parallel ($k = 1$), series ($k = n$) and all intermediate redundancy levels, and it is among the most widely studied configurations in reliability engineering (Barlow & Proschan, 1975; Kuo & Zuo, 2003; Mahani, Jamali et al., 2020; Mahani, Nazemi et al., 2020; Rausand & H oyland, 2004). Three features of these systems complicate maintenance planning: **(1) Load sharing.** When a unit fails, the survivors carry more load and deteriorate faster, so the deterioration processes of the units are stochastically dependent (Xu, Huyang et al., 2018; Xu, Jianyu et al., 2019). **(2) Multi-state** **degradation.** Units rarely fail without warning. They pass through degraded states in which they still operate, but at reduced output, so a system can remain functional while producing below demand; **(3) Costly and imperfect maintenance.** Remote and offshore assets require vessels and specialized crews, which makes it attractive to batch interventions. Repairs also often leave components only partially restored. Condition monitoring through SCADA data, vibration sensors and flow metering now makes the condition of each unit observable, and statistical machine learning methods can classify the health state of each unit from these signals (Arabzadeh Jamali & Pham, 2023). Maintenance can therefore be based on the system state rather than on a calendar schedule. The practical question is when to dispatch a maintenance crew. Intervening early limits shortfall and protects the surviving units from overload. Waiting longer spreads the mobilization cost over more repairs. Answering this question requires a model that captures load sharing, multi-state degradation, production shortfall and imperfect repair together. Despite the maturity of the $k$-out-of-$n$ literature, this combination has received little attention. This paper addresses this gap by developing such a model and deriving exact optimal condition-based maintenance policies for it.

## 1.1 Load Sharing in Engineering Systems

In a load-sharing system, the demand on the system is carried jointly by its operational units. When a unit fails, its share of the load is redistributed among the survivors, which raises the stress on each of them and accelerates their deterioration and failure. Degraded units remain in service and continue to carry their share of the load, but they deliver less output. The mechanism arises in a wide range of engineering assets:

**Parallel pump stations (water distribution, cooling-water circulation).** When a pump trips, the remaining pumps move along their characteristic curves to higher flow, away from the best-efficiency point. This raises radial bearing loads, vibration, seal wear and cavitation risk. A pump with a worn impeller stays in service but delivers reduced flow.

**Parallel transformers and power feeders.** Load redistributes according to the impedances of the surviving units. Higher current raises the winding hot-spot temperature, and insulation aging accelerates approximately exponentially with hot-spot temperature, as codified in transformer loading guides.

**Multi-engine aircraft and multi-generator power plants.** After an engine or generator loss, the remaining units operate at higher thrust or output. This raises turbine inlet temperatures and accelerates creep and fatigue damage.

**Structural load-bearing members (wire ropes, multi-strand cables, bolted joints).** Load shed by a broken or corroded strand is transferred to the intact strands. This is the classical fiber-bundle setting.

**Redundant computing and power-supply units** ($N + 1$ server clusters, data-center power supplies). Load balancers shift traffic or current to the surviving units, raising their utilization and operating temperature.

**Wind farms under production commitments.** Here the redistribution is operational rather than mechanical. To meet a contracted output when turbines are unavailable or derated, operators may run the remaining turbines in up-rated or power-boost modes or reduce curtailment margins. Both increase drivetrain torque and fatigue loading.

In each case, the stress on a surviving unit grows with the share of the load it must carry. This motivates the state-dependent acceleration factors of Section 3.3.

## 1.2 Literature Review

**Maintenance of $k$-out-of-$n$ systems with load sharing.** Early maintenance optimization models for $k$-out-of-$n$ systems assumed binary component states and independent failures (Nakagawa, 2005; Pham, 2006). Such models cannot distinguish gradual degradation from failure, so they cannot separate preventive from corrective maintenance opportunities. Recent work has added stochastic dependence: Wu & Cui (2022) analyze load-sharing $k$-out-of-$n$ systems with interacting Markov subsystems. Cai et al. (2023) show that ignoring auxiliary load redistribution can substantially underestimate failure risk. Zhang et al. (2023) cast the problem as a POMDP under partially observable load-sharing dynamics. Liu, Wang et al. (2024) demonstrate cost savings from non-periodic inspection in $k$-out-of-$n$: G systems. Nezakati & Razmkhah (2020) and Park et al. (2024) examine reliability and optimal redundancy under load sharing. Arabzadeh Jamali & Pham (2022) propose an opportunistic maintenance model for load-sharing k-out-of-n systems with exponential two-state components, in which each failure raises the failure rates of the survivors through a tampered failure rate model. Failed components are minimally repaired in an initial interval and later replaced together with opportunistic preventive maintenance of the survivors. Shock-induced failures have also received attention. Wang et al. (2026) study polygonal $k$-out-of-$n$ systems under mixed shock sources and derive optimal preventive replacement times, modeling failure through cumulative and extreme shocks rather than gradual degradation. The present paper differs from these works in three respects. It captures both gradual deterioration and abrupt failure in a single bivariate CTMC. It represents endogenous load redistribution through state-dependent acceleration factors. And it optimizes the long-run cost rate over threshold policies.

**Multi-state degradation and condition-based maintenance.** Multi-state reliability frameworks (Levitin, 2005; Lisnianski & Levitin, 2003; Liu, Y., Xiahou et al., 2024) let components pass through intermediate health states, so that preventive maintenance can be triggered before outright failure. The three-state (healthy / degraded / failed) model adopted here is the minimal representation that captures this opportunity. Yu et al. (2018) develop a continuous-time Markov model for multi-state degraded repairable systems with negative repair effects and apply it to automotive components. They show that multi-state modeling combined with imperfect repair captures failure patterns that two-state models cannot, but they do not consider load sharing. Condition-based maintenance (CBM) uses observed condition information to trigger interventions, instead of age-based schedules. Lu et al. (2007) link deterioration prediction, condition monitoring and maintenance cost analysis for continuously deteriorating systems. The threshold policies of Grall et al. (2002) and Liao et al. (2006) for continuous-time stochastic deterioration remain among the most tractable and widely used CBM structures. Recent reviews by ZHAO et al. (2025) and Dong et al. (2025) identify stochastic dependence through load sharing, imperfect maintenance and production penalties as a primary frontier of CBM research. Xu et al. (2021) and Zhao et al. (2023) extend threshold policies to multi-component systems with stochastic dependence modeled through copulas or heterogeneous failure dependences. Zhang et al. (2025) propose a CBM policy for multi-component systems that combines stochastic dependence with a quality-loss cost objective, which is closely related to the production shortfall penalty considered here. The present paper provides a complementary analytical treatment, deriving exact cost-rate expressions through a bivariate CTMC and renewal–reward formulation.

**Production performance and maintenance integration.** Degraded components often continue to operate at reduced capacity: wind turbines with developing gearbox faults, pumps with impeller wear, manufacturing cells with worn tooling. Operating in degraded states therefore incurs production shortfall costs when systems must meet external demand commitments. Sun et al. (2023) develop a robust CBM–production planning framework and show that misspecification of the production–degradation relation is costly. Yildirim et al. (2016) demonstrate that condition-dependent adjustment of the production rate reduces combined costs. Huang et al. (2022) identify maintenance and penalty costs as the dominant cost drivers under yield-rate commitments. For load-sharing $k$-out-of-$n$ systems, the production dimension is especially important, because system output changes in discrete steps with the number and condition of operational components.

**Imperfect repair.** The as-good-as-new assumption is a standard but often unrealistic simplification. Residual stress, workmanship variability and non-original spare parts frequently leave components only partially restored. Foundational treatments include the virtual-age models of Kijima & Sumita (1986) and the reviews of Pham & Wang (1996) and Doyen & Gaudoin (2004). Van & Bérenguer (2012) develop a CBM policy under imperfect preventive repair for a continuously deteriorating production system. They show that the optimal maintenance threshold depends sensitively on repair efficiency, which directly motivates the imperfect-repair extension in Section 3.8. Several studies model imperfect maintenance as a probabilistic reduction in component condition: Liu & Huang (2010) within a multi-state Markov framework, and Xu et al. (2021) within a copula-based continuous degradation framework. Mosayebi Omshi & Grall (2021) show how repair effectiveness interacts with the optimal threshold under renewal–reward theory, and Cheng & Zhao (2023) study imperfect repair for dependent two-component systems. Imperfect repair has not, however, been analyzed for load-sharing multi-component systems operating under a production shortfall cost, which is the combination this paper addresses.

### 1.3 Research Gap and Contribution

Existing work on load-sharing $k$-out-of-$n$ systems has not jointly addressed four modeling features: (i) multi-state component degradation with both gradual and abrupt failure pathways; (ii) state-dependent load-sharing acceleration that couples component deterioration processes; (iii) a production-performance cost structure that penalizes demand shortfall; (iv) imperfect repair within a Markov renewal framework with state-dependent restart distributions. Load-sharing studies typically assume binary component states or omit production costs. Multi-state degradation studies typically assume independent components, and imperfect repair studies mostly ignore load-sharing dynamics. This paper unifies these four features in a single analytical framework. The main contributions are as follows.

**A bivariate CTMC for load-sharing *k*-out-of-*n* systems**. The model uses power-law acceleration factors and generalizes both independent-component models and binary-state load-sharing models. The resulting component lifetime is phase-type with an increasing failure rate.

**An integrated reliability–performance cost structure.** The model accounts for output from healthy and degraded components and penalizes demand shortfall. Maintenance timing and production losses are therefore optimized jointly.

**Exact analytical maintenance optimization.** First-step analysis of the embedded Markov chain is combined with renewal–reward theory. Cycle length, cycle operating cost and the long-run cost rate are obtained from finite linear systems, without simulation or approximation.

**An imperfect-repair extension.** It is based on a Markov renewal formulation with a binomial repair kernel and a state-dependent post-maintenance distribution, and it reduces to perfect repair as a special case.

The remainder of the paper is organized as follows. Section 2 presents the problem description, the component deterioration model and the assumptions. Section 3 develops the bivariate CTMC, the threshold policy, the first-passage and renewal–reward analysis, the structural properties of the cost rate and the imperfect-repair extension, and discusses robustness to maintenance duration and imperfect monitoring. Section 4 reports the wind farm case study, including a comparison with periodic maintenance and sensitivity to load sharing, demand, cost parameters and repair quality. Section 5 concludes the paper.

### Nomenclature

| **Symbol** | **Description** |
| --- | --- |
| $n, k$ | Number of components; minimum number of non-failed components required for operation |
| $X(t) = (N_2(t), N_1(t))$ | System state: numbers of failed and degraded components at time $t$ |
| $h(i,j) = n - i - j$ | Number of healthy components in state $(i,j)$ |
| $\lambda_{01}, \lambda_{12}, \lambda_{02}$ | Baseline rates: healthy→degraded, degraded→failed, healthy→failed |
| $\phi_H(i,j), \phi_D(i,j), \phi_F(i,j)$ | Load-sharing acceleration factors |
| $\gamma_H, \gamma_D, \gamma_F$ | Load-sharing sensitivity exponents |
| $c(i,j)$ | Operating cost rate in state $(i,j)$ |
| $C_0, C_F, C_D$ | Maintenance setup cost; corrective cost per failed unit; preventive cost per degraded unit |
| $P_0, P_1$ | Production rates of healthy and degraded components |
| $D$ | System demand rate |
| $\alpha$ | Penalty per unit of unmet demand |
| $\pi_j^{(r)}$ | Probability of triggering at boundary state $(r,j)$ |
| $E[J_r]$ | Expected number of degraded components at triggering |
| $p_F, p_D$ | Repair-effectiveness probabilities (corrective, preventive) |

## 2. Problem Description and Assumptions

### 2.1 Problem Description

We consider a load-sharing k-out-of-n system of $n$ identical components operating in parallel to meet a constant demand rate $D$. The system is functional if and only if at least $k$ components are non-failed. Each component evolves through three condition states: healthy (0), degraded (1), failed (2), where healthy and degraded components are operational. Since the components are identical, the system state is described by the pair $(i,j)$ where $i$ is the number of failed components and $j$ the number of degraded components. The number of healthy components is $h(i,j) = n - i - j$. The system is functional in state $(i,j)$ if $\mathrm{Up}(i) = \mathbb{1}\{n - i \geq k\} = 1$, that is, if $i \leq n - k$. Components deteriorate according to a continuous-time Markov chain (CTMC) whose transition intensities depend on the system state through load sharing (Sections 2.2 and 3.3). A healthy component produces at rate $P_0$ and a degraded component at the reduced rate $P_1 = \rho P_0$, with $\rho \in (0,1)$. The system output is therefore $\Pi(i,j) = (n - i - j)P_0 + jP_1$. Unmet demand is penalized at rate $\alpha$ per unit per unit time, which gives the operating cost rate

$$c(i,j) = \alpha\left(D - \Pi(i,j)\right)^+ \tag{1}$$

The reliability criterion and the demand criterion do not coincide. The system can be functional $(i \leq n - k)$ while producing below demand, so deterioration imposes an economic cost well before system failure. Maintenance follows a condition-based threshold policy, where it is initiated the first time the number of failed components reaches $r \in \{1, \ldots, n - k\}$. At that point, all failed components receive corrective maintenance (CM), and all degraded components receive preventive maintenance (PM). The decision problem is to find the threshold $r^*$ that minimizes the long-run expected average cost rate $g(r)$. This rate comprises shortfall penalties accumulated during operation and maintenance costs incurred at each intervention. The expected cycle length and cycle cost are first-passage quantities, obtained by first-step analysis of the embedded Markov chain. $g(r)$ then follows from the renewal–reward theorem, and $r^*$ is identified by exact evaluation over the finite policy class (Section 3).

## 2.2 Component Deterioration Model

Each component follows a three-state CTMC with state-dependent intensities (Fig. 1). The healthy→degraded transition (0→1) represents wear-out accumulation. The degraded→failed transition (1→2) represents functional failure. Although physical degradation is continuous, a component is classified as degraded once its condition crosses a threshold beyond which its failure rate becomes non-negligible. A direct healthy→failed transition (0→2) models abrupt failure from overload or external shock. The baseline rates are $\lambda_{01}$, $\lambda_{12}$ and $\lambda_{02}$, with $\lambda_{02} < \lambda_{01} < \lambda_{12}$. A degraded component fails faster than a healthy one degrades, and abrupt failures are rarer than gradual deterioration; in typical applications $\lambda_{02} \ll \lambda_{01}$. Under load sharing these rates are multiplied by the acceleration factors $\phi_H(i,j), \phi_D(i,j)$ and $\phi_F(i,j) \geq 1$ specified in Section 3.3. Exponentially distributed sojourn times within each condition state do not imply a memoryless component lifetime. The lifetime of a component is the time from the healthy state to failure. It is the absorption time of the three-state chain, which follows a phase-type distribution whose hazard rate increases with age.

**Proposition 1 (Increasing failure rate).** *Consider a component that starts healthy and evolves under fixed load with rates* $\lambda_{01}, \lambda_{12}$ *and* $\lambda_{02}$. *Let* $q(t)$ *be the probability that it is degraded at time* $t$, *given that it has not failed. Its lifetime hazard rate is* $h(t) = \lambda_{02} + q(t)\,(\lambda_{12} - \lambda_{02})$, *where* $q$ *satisfies*

$$q'(t) = (1 - q)[\lambda_{01} - (\lambda_{12} - \lambda_{02})\,q], \qquad q(0) = 0$$

*If* $\lambda_{12} > \lambda_{02}$, *then* $h(t)$ *is non-decreasing. It increases from* $h(0) = \lambda_{02}$ *to* $\lim_{t \to \infty} h(t) = min(\lambda_{01} + \lambda_{02},\ \lambda_{12})$.

The hazard of a surviving component therefore rises with both its own condition and the condition of the system. Memorylessness applies only to the residual sojourn within a condition state. This is the standard assumption in Markov multi-state degradation models (Lisnianski & Levitin, 2003), and it is what makes the analysis of Section 3 exact. When within-state aging is significant, the degraded state can be refined into several sub-states. Phase-type distributions are dense in the class of lifetime distributions (Asmussen, 2003) so any wear-out profile can be approximated arbitrarily closely. The cost is a larger state space, and the analysis of Section 3 applies on the enlarged state space without modification.

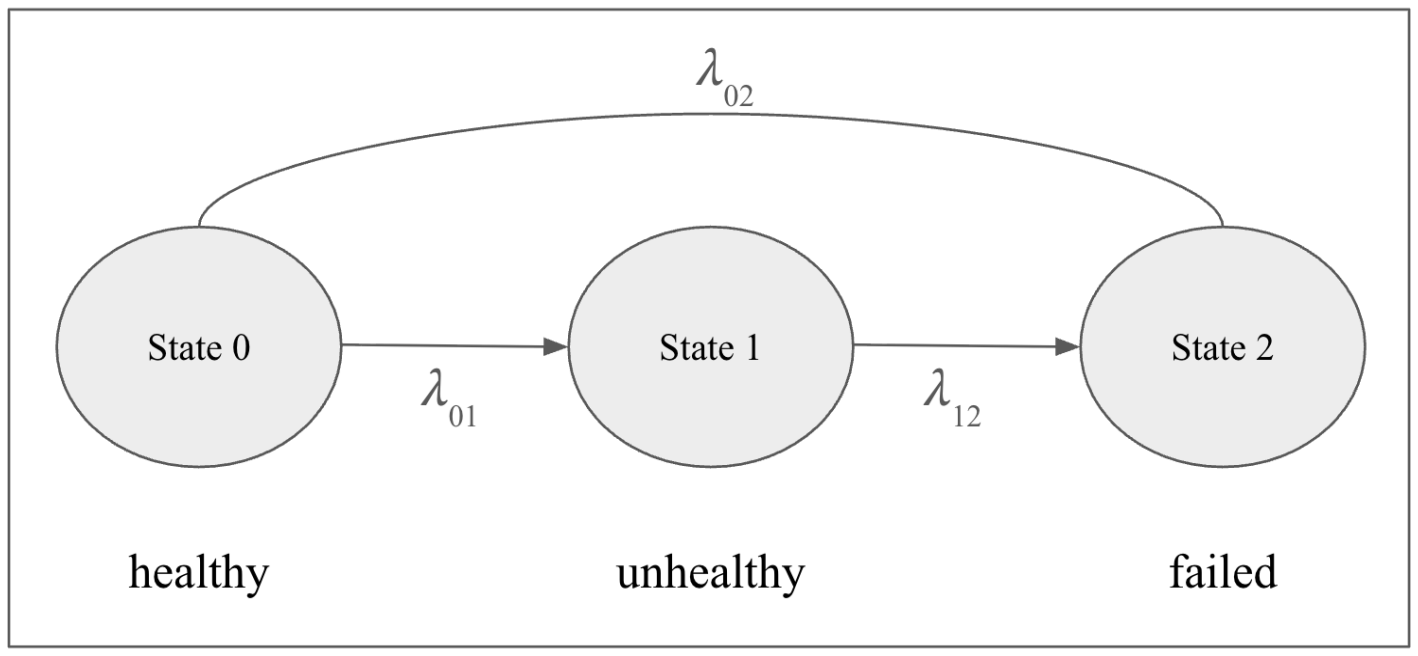

**Figure 1. Component state transitions.** Circles denote the three component states (healthy, degraded, failed); arrows indicate the admissible transitions with their baseline rates.

## 2.3 Model Assumptions

The proposed CBM model is developed under the following assumptions. For each, we state its scope and justification and indicate where it is relaxed.

**A1. Identical components and exchangeability.** All $n$ components are statistically identical and interchangeable, so the system state is fully characterized by the aggregate counts $(i,j)$ of failed and degraded components, rather than by component identities. Exchangeability reduces the state space from $3^n$ individual configurations to $O(n^2)$ aggregated states, which is essential for the tractability of the first-passage and renewal–reward analysis. This is the standard baseline in the load-sharing reliability literature; heterogeneous components are left for future work.

**A2. Continuous-time Markov deterioration.** Each component evolves through the condition states {0, 1, 2} according to a CTMC with exponentially distributed sojourn times in each state. Transition intensities may depend on the system state $(i,j)$ through load-sharing, but not on the elapsed time in the current state. Memorylessness applies to the residual sojourn within a condition state, not to the component lifetime, which has an increasing failure rate (Proposition 1). This property makes the generator, embedded jump chain, first-passage systems and renewal–reward decomposition of Section 3 exact.

**A3. Load-sharing induced stochastic dependence.** The deterioration and failure rates of operational components increase as components fail, reflecting load redistribution (Section 1.1). Baseline rates are multiplied by acceleration factors $\phi_H(i,j), \phi_D(i,j)$ and $\phi_F(i,j) \geq 1$, which depend on the system state through the number of failed components $i$. This couples the deterioration processes of individual components through the system state, while preserving the Markov property of $X(t) = \big(I(t), J(t)\big)$. The factors follow load-share models in which the failure rates of the survivors are multiplied after each failure (Arabzadeh Jamali & Pham, 2022; Kvam & Pena, 2005; Shao & Lamberson, 1991). Their power-law form (Section 3.3) corresponds to the inverse-power-law life–stress relationship (Nelson, 2009). Setting all load-sensitivity exponents to zero gives $\varphi \equiv 1$ and recovers the independent-component model.

**A4. Constant demand and production shortfall cost.** The system must meet a constant demand rate $D$, and unmet demand is penalized at rate $\alpha$ per unit per unit time (Eq. 1). This reflects systems operating under contractual output obligations, such as power purchase agreements, water-supply concessions and service-level agreements. We assume $D \leq nP_0$, so a fully healthy system meets demand and the CBM policy has a well-defined economic motivation. Stochastic demand can also be accommodated, provided it is stationary and independent of the deterioration process. The shortfall rate is then replaced by its expectation, $c(i,j) = \alpha E\left[\big(D - \Pi(i,j)\big)^+\right]$. This remains a function of $(i,j)$ only, so the structure of the analysis is preserved. Replacing $D$ by its mean would understate the shortfall cost, because the shortfall is convex in demand.

**A5. Perfect and instantaneous maintenance (baseline).** In the baseline model, every component receiving maintenance is restored to the healthy state with probability one. Maintenance duration is negligible relative to the cycle length. Restoration to as-good-as-new is accurate when failed components are replaced by new units (e.g., pump impellers, circuit breakers, turbine gearboxes) or when degraded components receive a full overhaul. Instantaneous duration is appropriate when maintenance is performed online in hot-standby configurations or when duration costs are absorbed into the fixed setup cost $C_0$. Section 3.8 relaxes perfect restoration to imperfect repair, with restoration probabilities $p_F, p_D \in (0,1]$. The baseline is recovered at $p_F = p_D = 1$, and the gap between the two cost rates quantifies the economic value of maintenance quality. The effect of random maintenance durations is analyzed in Section 3.10.1.

**A6. Immediate failure detection.** Component failures are detected as they occur, and the condition of every component is identified at each maintenance epoch. Failure is self-announcing in the target applications: a failed pump stops delivering flow, a feeder trips its breaker, and a turbine reports a stop through SCADA. It is also routinely captured by industrial condition-monitoring systems. Because the threshold policy acts on the failed count only, continuous observation of the healthy/degraded distinction between maintenance epochs is not required. Section 3.10.2 examines delayed failure detection and misclassification, and the role of the model as a perfect-information benchmark.

**A7. Threshold policy structure.** Maintenance is initiated when the system enters the triggering set $\{(r,j): 0 \le j \le n-r\}$, for a fixed threshold $r \in \{1, \ldots, n-k\}$. Each transition increases the failed count by at most one, and failures are detected immediately (A6). The process therefore enters $B_r$ before it can reach the failure set $\{i > n-k\}$, so the system never fails under an admissible policy. The value $r = n-k+1$ corresponds to run-to-failure and is excluded. Under perfect repair, the process returns to $(0,0)$ at every maintenance epoch. Successive cycles are therefore i.i.d., and the long-run average cost rate $g(r)$ follows from the renewal–reward theorem. Under imperfect repair, the post-maintenance states form a Markov chain, and $g(r)$ follows from the Markov renewal formulation of Section 3.8.

## 3. Mathematical Model and Policy Definition

This section formulates the maintenance problem and develops the machinery needed to evaluate and optimize threshold-based CBM policies. Throughout, the system is the load-sharing *k*-out-of-*n* system of $n$ identical components supplying demand $D$, as described in Section 2.

### 3.1 State Space and CTMC Structure

Let $N_2(t)$ and $N_1(t)$ denote the numbers of failed and degraded components at time $t$. The aggregated system state is the bivariate process

$$X(t) = \big(I(t), J(t)\big) = \big(N_2(t), N_1(t)\big), \quad t \ge 0 \tag{2}$$

with $X(0) = (0,0)$. The healthy count $h(i,j) = n - i - j$ is determined by $(i,j)$ and is omitted from the state vector. The state space $S = \{(i,j) : i \ge 0, j \ge 0, i + j \le n\}$ partitions into the operational subset $\mathcal{S}_{\text{up}} = \{(i,j) \in S : i \le n - k\}$ and the system-down subset $\mathcal{S}_{\text{down}}$. The number of operational states is

$$\left|S_{\text{up}}\right| = \sum_{i=0}^{n-k} (n - i + 1) = \frac{(n+1)(n+2) - k(k+1)}{2}.$$

Under any threshold policy with $r \le n - k$, maintenance is triggered before $\mathcal{S}_{\text{down}}$ is reached (Assumption A7), so the process evolves on $\mathcal{S}_{\text{up}}$.

**Single-jump property.** Component transitions occur at continuously distributed times, so the probability that two components change state simultaneously is zero. Each transition of $X(t)$ therefore changes the state of exactly one component. From any $(i,j) \in S_{\text{up}}$ the system can move only to one of three neighboring states:

- $(i,j) \rightarrow (i, j+1)$: a healthy component degrades ($0 \rightarrow 1$);
- $(i,j) \rightarrow (i+1, j-1)$: a degraded component fails ($1 \rightarrow 2$);
- $(i,j) \rightarrow (i+1, j)$: a healthy component fails abruptly ($0 \rightarrow 2$).

Component sojourn times are exponential, and transition rates depend only on the current system state (Assumptions A2–A3). Hence $\{X(t)\}$ is a CTMC on $S_{\text{up}}$. By the single-jump property, its generator $Q$ has at most three non-zero off-diagonal entries per row, which produces the lattice structure in Fig. 2.

### 3.2 Threshold Maintenance Policy

We consider a stationary threshold policy indexed by an integer $r \in \{1, \ldots, n - k\}$. Maintenance is initiated the first time the failed count reaches $r$. Corrective maintenance (CM) is then applied to the $r$ failed components, and preventive maintenance (PM) to all $j$ degraded components. The triggering set and its first hitting time are

$$\mathcal{B}_r = \{(i,j) \in \mathcal{S}_{\text{up}} : i \geq r\}, \qquad \tau_r = \inf\{t \geq 0 : X(t) \in \mathcal{B}_r\} \tag{3}$$

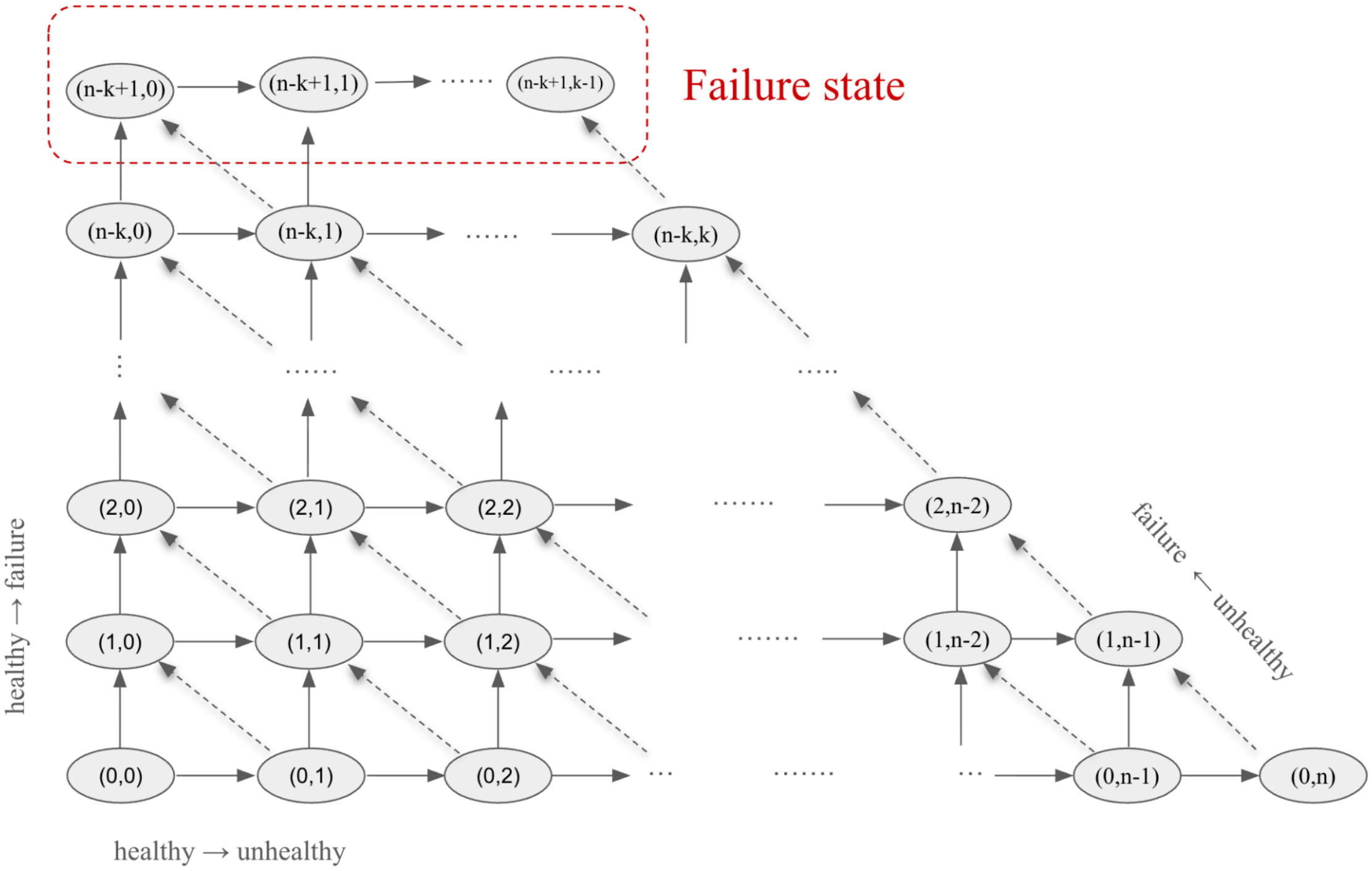

**Figure 2 .** State-space diagram of the system CTMC. Horizontal arrows: 0 → 1; vertical arrows: 0 → 2 (abrupt); diagonal arrows: 1 → 2. The red dashed region collects the system-down states $S_{down}$. Axes: j (degraded count, horizontal) and i (failed count, vertical).

The threshold governs the trade-off between preventive and corrective maintenance. A small $r$ induces frequent interventions, each involving few corrective repairs and little time below demand. A large $r$ saves setup costs but prolongs operation with failed and degraded components; this raises both shortfall costs and the corrective workload per intervention. $r = n - k + 1$ corresponds to run-to-failure and is excluded (Assumption A7). Under perfect repair, the process returns to $(0,0)$ at each maintenance epoch, so successive cycles are i.i.d. By the renewal–reward theorem, the long-run average cost rate is

$$g(r) = \frac{E[\text{cycle cost}]}{E[\text{cycle length}]} \tag{4}$$

Sections 3.3–3.6 derive both expectations exactly, and Section 3.8 extends the analysis to imperfect repair.

### 3.3 Load-Sharing Transition Intensities

When $i$ components have failed, the $n - i$ non-failed components carry the total system load. Degraded components remain in service and continue to carry their share of the load, but they produce less. The resulting loss of output is captured by the production shortfall cost, Eq. (1). Following standard load-sharing models (Kvam & Pena, 2005; Liu, Yu & Huang, 2010; Shao & Lamberson, 1991), the stress amplification on each non-failed component is a power function of the load ratio $n/(n-i)$:

$$\phi_H(i,j) = \left(\frac{n}{n-i}\right)^{\gamma_{\mathrm{H}}}, \quad \phi_D(i,j) = \left(\frac{n}{n-i}\right)^{\gamma_{\mathrm{D}}}, \quad \phi_F(i,j) = \left(\frac{n}{n-i}\right)^{\gamma_{\mathrm{F}}} \tag{5}$$

where $\gamma_H, \gamma_D, \gamma_F \geq 0$ are load-sensitivity exponents that govern how strongly each transition type responds to load (Nelson, 2009). Since the stress on each non-failed component is proportional to $n/(n-i)$, transition rates scale as $\left(n/(n-i)\right)^{\gamma}$. The factors have three properties: (i) $\varphi(\cdot) \geq 1$ with equality at $i = 0$; (ii) each factor is strictly increasing in $i$ when the corresponding $\gamma > 0$; and (iii) setting $\gamma_H = \gamma_D = \gamma_F = 0$ recovers the independent-component baseline $\varphi \equiv 1$. Writing $h \equiv h(i,j) = n - i - j$ and using (5), the non-zero transition intensities of the CTMC at state $(i,j) \in \mathcal{S}_{\mathrm{up}}$ are

$$q_{(i,j),(i,j+1)} = h\,\lambda_{01}\,\phi_H(i,j) \tag{6}$$

$$q_{(i,j),(i+1,j-1)} = j\,\lambda_{12}\,\phi_D(i,j) \tag{7}$$

$$q_{(i,j),(i+1,j)} = h\,\lambda_{02}\,\phi_F(i,j) \tag{8}$$

Each intensity is the superposition of component-level transitions that are conditionally independent given the system state. Each of the $h$ healthy components degrades at rate $\lambda_{01}\phi_H(i,j)$ and fails abruptly at rate $\lambda_{02}\phi_F(i,j)$. Each of the $j$ degraded components fails at rate $\lambda_{12}\phi_D(i,j)$. The rates in (6)–(8) vanish automatically when $h = 0$ or $j = 0$.

### 3.4 Sojourn Distribution and Embedded Jump Chain

The total leaving rate from state $(i,j)$ is

$$\nu(i,j) = q_{(i,j),(i,j+1)} + q_{(i,j),(i+1,j-1)} + q_{(i,j),(i+1,j)} \tag{9}$$

and the sojourn time in state $(i,j)$ is exponentially distributed with rate $\nu(i,j)$. The CTMC is non-explosive because its state space is finite. Given $\lambda_{01}, \lambda_{12} > 0$, we have $\nu(i,j) > 0$ whenever $h + j = n - i > 0$, so no operational state is absorbing. The sequence of states visited by $X(t)$ forms an embedded discrete-time Markov chain with one-step transition probabilities

$$p_{(i,j)\to(i',j')} = \frac{q_{(i,j),(i',j')}}{\nu(i,j)}, \qquad (i,j) \neq (i',j') \tag{10}$$

These three probabilities sum to one for every $(i,j) \in S_{up}$ with $\nu(i,j) > 0$.

Every transition increases the quantity $2i + j$ , so no state is ever revisited, and the embedded chain is acyclic. Ordering states by increasing $2i + j$ makes its transition matrix strictly upper triangular. Under threshold $r$, every state with $i < r$ satisfies $2i + j \leq n + r - 1$. Every path therefore enters $\mathcal{B}_r$ after at most $n + r$ transitions.

### 3.5 Mean Time to Maintenance Initiation

Let $S_r = \{(i,j) \in S_{\mathrm{up}} : i < r\}$ denote the transient states under threshold $r$. For $(i,j) \in S_r$, define the mean time to maintenance initiation $m(i,j) = E_{(i,j)}[\tau_r]$, with $m(i,j) = 0$ on $\mathcal{B}_r$. First-step analysis on the embedded chain gives

$$m_{i,j} = \frac{1}{\nu(i,j)} + \sum_{(i',j') \notin \mathcal{B}_r} p_{(i,j)\to(i',j')}\, m_{i',j'} \tag{11}$$

Where $\frac{1}{\nu(i,j)}$ is the expected sojourn time in state $(i,j)$ and the sum is the expected remaining time from the next state. In matrix form, let $P_{S_r}$ be the embedded transition matrix restricted to $S_r$, $m$ the vector of $m(i,j)$, and $d$ the vector with entries $1/\nu(i,j)$. Then

$$\left(I - P_{S_r}\right) m = d \tag{12}$$

Every path from $S_r$ reaches $B_r$ in finite steps (Section 3.4), so $I - P_{S_r}$ is non-singular and (12) has a unique solution. System (12) is equivalent to $-Q_{S_r} m = 1$, where $Q_{S_r}$ is the generator restricted to $S_r$. Under perfect repair every cycle starts from $(0,0)$ , therefore the expected cycle length is

$$E[L_r] = m(0,0) \tag{13}$$

## 3.6 Expected Cycle Cost and Long-Run Average Cost Rate

**Cycle cost.** Let $c(i,j)$ be the operating (shortfall) cost rate of Eq. (1). Under threshold $r$, the cost of one cycle is the operating cost accumulated until the trigger, plus the maintenance cost at the trigger:

$$C_{cycle}^{(r)} = \int_0^{\tau_r} c\big(X(t)\big)\, dt + C_{\text{maint}}(r) \tag{14}$$

**Expected operating cost.** Define $u(i,j) = E_{(i,j)}\left[\int_0^{\tau_r} c\big(X(t)\big)\, dt\right]$, with boundary $u(i,j) = 0$ on $\mathcal{B}_r$ . First-step analysis parallel to (11) gives

$$u(i,j) = \frac{c(i,j)}{\nu(i,j)} + \sum_{(i',j') \in S_r} p_{(i,j)\to(i',j')}\, u(i',j'), \qquad (i,j) \in S_r \tag{15}$$

where $c(i,j)/\nu(i,j)$ is the expected operating cost accumulated during the sojourn in $(i,j)$. System (15) has the same coefficient matrix as (12). The expected operating cost per cycle is $u(0,0)$.

**Production shortfall cost.** The operating cost rate $c(i,j)$ models the economic penalty of running the system below demand. With healthy and degraded production rates $P_0$ and $P_1 < P_0$ , the total production rate in state $(i,j)$ is

$$\Pi(i,j) = h(i,j)P_0 + jP_1$$

Any shortfall between production and demand incurs the penalty of Eq (1)

$$c(i,j) = \alpha\left(D - \Pi(i,j)\right)^+$$

where $(x)^+ = \max\{x, 0\}$ and $\alpha > 0$ is the unit penalty cost. The assumption $D \leq nP_0$ (A4) ensures $c(0,0) = 0$, so shortfall arises only after components degrade or fail.

**Triggering-state distribution.** For $j^* \in \{0, \ldots, n-r\}$, let $a^{(j^*)}(i,j) = \Pr\limits_{(i,j)}\{X(\tau_r) = (r, j^*)\}$. On the boundary, $a^{(j^*)}(r,j) = 1$ if $j = j^*$ and $0$ otherwise. First-step analysis gives, for $(i,j) \in S_r$,

$$a^{(j^*)}(i,j) = \sum_{(i',j') \in S_r} p_{(i,j)\to(i',j')}\, a^{(j^*)}(i',j') + p_{(i,j)\to(r,j^*)} \tag{16}$$

The triggering-state distribution from $(0,0)$ is

$$\pi_j^{(r)} = a^{(j)}(0,0), \qquad j = 0, \ldots, n-r, \qquad \sum_{j=0}^{n-r} \pi_j^{(r)} = 1 \tag{17}$$

and $E[J_r] = \sum_j j\, \pi_j^{(r)}$.

**Expected maintenance cost.** The trigger occurs exactly at $I = r$, so the expected maintenance cost per cycle is

$$C_{\text{maint}}(r) = C_0 + C_F\, r + C_D\, E[J_r] \tag{18}$$

where $C_0$ is the setup cost, $C_F$ the corrective cost per failed component, and $C_D$ the preventive cost per degraded component.

**Long-run average cost rate.** Combining (13), (15), and (18), the renewal–reward theorem gives the long-run expected average cost rate under threshold $r$ as

$$g(r) = \frac{u(0,0) + C_0 + C_F\, r + C_D\, E[J_r]}{m(0,0)} \tag{19}$$

The optimal threshold is obtained by solving

$$r^* = \arg\min_{r \in \{1,\ldots,n-k\}} g(r) \tag{20}$$

Expression (19) is exact: for each r, the quantities $m(0,0), u(0,0)$, and $\pi^{(r)}$ are from finite linear systems that share the coefficient matrix $I - P_{S_r}$, without simulation or approximation. Because the embedded chain is acyclic, Algorithm 1 obtains $m$, $u$ and $E[J_r]$ in $O(|S_r|)$ operations per threshold, and the full triggering distribution needed under imperfect repair in $O(n|S_r|)$.

**Algorithm 1**. **Exact evaluation of threshold policies.**

**Input:** $n, k, \alpha$; rates $\lambda_{01}, \lambda_{12}, \lambda_{02}$; exponents $\gamma_H, \gamma_D, \gamma_F$; $P_0, P_1, D$; costs $C_0, C_F, C_D$.

1. **State space.** Enumerate $S_{\mathrm{up}} = \{(i,j): 0 \le i \le n-k,\ 0 \le j \le n-i\}$, with $|S_{\mathrm{up}}| = \sum_{i=0}^{n-k}(n-i+1) = O(n^2)$.
2. **Transition intensities.** For each $(i,j) \in S_{\mathrm{up}}$, compute $h = n - i - j$, the load-sharing factors (5), the three intensities (6)–(8), the exit rate $\nu(i,j)$ (9), the jump probabilities (10) and the shortfall cost rate $c(i,j)$ (1).
3. **For each threshold** $r = 1, \ldots, n-k$**:**
   - (a) Set $S_r = \{(i,j) \in S_{\mathrm{up}}: i < r\}$ and order its states by decreasing $2i + j$.
   - (b) Visit the states in this order. For each $(i,j)$:
     - $m(i,j) = 1/\nu(i,j) + \sum p\ m(\cdot)$;
     - $u(i,j) = c(i,j)/\nu(i,j) + \sum p\ u(\cdot)$;
     - $e(i,j) = \sum p\ e(\cdot)$, where each successor in $\mathcal{B}_r$ at $(r,j')$ contributes $j'$ in place of $e(\cdot)$.

     The sums run over the at most three successors of $(i,j)$. Successors in $\mathcal{B}_r$ contribute zero to $m$ and $u$, and successors in $S_r$ have already been computed.
   - (c) Set $E[J_r] = e(0,0)$ and evaluate $g(r)$ by (19).
4. **Optimal threshold.** $r^* = \arg\min\limits_{r} g(r)$. Equivalently, under Proposition 2(b), $r^*$ is the first $r$ with $\psi(r) \ge g(r)$.

## 3.7 Structural Properties of the Cost Rate

### 3.7.1 Unimodality and a First-Order Optimality Rule

Write $C(r) = u(0,0) + C_0 + C_F\, r + C_D\, E[J_r]$ and $T(r) = m(0,0)$ for the expected cycle cost and expected cycle length under threshold $r$, so that $g(r) = C(r)/T(r)$. For $r \in \{1, \ldots, n-k-1\}$, let $\Delta C(r) = C(r+1) - C(r)$ and $\Delta T(r) = T(r+1) - T(r)$, and let $m_{r+1}$ and $u_{r+1}$ denote the first-passage quantities under threshold $r+1$. By the strong Markov property at $\tau_r$,

$$\Delta T(r) = \sum_{j=0}^{n-r} \pi_j^{(r)}\, m_{r+1}(r,j), \qquad \Delta C(r) = \sum_{j=0}^{n-r} \pi_j^{(r)}\, u_{r+1}(r,j) + C_F + C_D(E[J_{r+1}] - E[J_r]). \tag{21}$$

Here $\Delta T(r) > 0$ is the expected time the system spends with exactly $r$ failed components. The ratio

$$\psi(r) = \frac{\Delta C(r)}{\Delta T(r)} \tag{22}$$

is the marginal cost rate of deferral: the additional cost of postponing maintenance from the $r$-th to the $(r+1)$-th failure, per unit of additional operating time.

**Proposition 2 (Marginal cost criterion and sufficient condition for unimodality).**

*(a) For every* $r \in \{1, \ldots, n-k-1\}$*,*

$$g(r+1) - g(r) = \frac{\Delta T(r)}{T(r+1)} \left( \psi(r) - g(r) \right).$$

*Hence the cost rate increases from* $r$ *to* $r+1$ *if and only if the marginal cost rate of deferral exceeds the current average cost rate.*

*(b) Let* $\hat{r} = min\{r : \psi(r) \geq g(r)\}$*, with* $\hat{r} = n-k$ *if no such* $r$ *exists. If* $\psi$ *is non-decreasing on* $\{\hat{r}, \ldots, n-k-1\}$*, then* $g$ *is strictly decreasing on* $\{1, \ldots, \hat{r}\}$ *and non-decreasing on* $\{\hat{r}, \ldots, n-k\}$*, so* $g$ *is unimodal and* $r^* = \hat{r}$*. In particular, this holds if* $\psi$ *is non-decreasing everywhere.*

*(c) If* $\psi$ *is strictly increasing on* $\{\hat{r}, \ldots, n-k-1\}$*, then* $\hat{r}$ *is the unique optimal threshold, except when* $\hat{r} < n-k$ *and* $\psi(\hat{r}) = g(\hat{r})$*. In that case, the optimal thresholds are exactly* $\hat{r}$ *and* $\hat{r}+1$*.*

Proposition 2(b) yields a first-order optimality rule: stop at the first threshold at which the marginal cost rate of deferral reaches the average cost rate. This is the discrete analogue of the classical optimality condition for age replacement under an increasing failure rate (Barlow & Proschan, 1975).

**Corollary 1 (Unimodality for binary components).** *Suppose all components start healthy and* $\lambda_{01} = 0$*, so that* $J(t) = 0$ *for all* $t$*. If* $\gamma_F \geq 1$*, then the average cost rate* $g(r)$ *is unimodal over the admissible thresholds.*

Corollary 1 identifies the mechanism. With $\gamma_F \geq 1$, the acceleration of each survivor at least offsets the shrinking number of survivors, so the aggregate failure rate $\nu(r, 0) = \lambda_{02} n^{\gamma_F} (n-r)^{1-\gamma_F}$ does not fall as failures accumulate. Each additional corrective repair is therefore spread over no more operating time, and deferral becomes progressively more expensive. When $\gamma_F < 1$, the aggregate failure rate falls as components fail, and $\psi(r)$ decreases wherever there is no shortfall. Unimodality is therefore not a universal property of the model, and the condition of Proposition 2(b) must be verified. In the three-state model, $\psi(r)$ decomposes as

$$\psi(r) = \bar{c}(r) + \frac{C_F + C_D (E[J_{r+1}] - E[J_r])}{\Delta T(r)}, \qquad \bar{c}(r) = \frac{1}{\Delta T(r)} \sum_{j=0}^{n-r} \pi_j^{(r)} \, u_{r+1}(r, j),$$

where $\bar{c}(r)$ is the time-average shortfall cost rate while $r$ components are failed. Two effects push $\psi(r)$ upward: (i) Every transition reduces system output (by $P_0 - P_1$, $P_1$ or $P_0$), so shortfall intensifies as the cycle progresses. (ii) Load sharing shortens $\Delta T(r)$ as $r$ grows, which raises the per-unit-time weight of the corrective cost.

The change in the expected degraded count at the trigger can act in either direction. The quantities in (21)–(22) are already computed during the exhaustive search of Section 3.6, so the condition of Proposition 2(b) is checked exactly at no additional cost.

### 3.7.2 Monotonicity of the Optimal Threshold in Load-Sharing Intensity

Let $\gamma = (\gamma_H, \gamma_D, \gamma_F)$, ordered componentwise, and write $g_\gamma(r)$ and $r^*(\gamma)$ to make the dependence explicit.

**Proposition 3 (Monotone threshold ordering).** *Suppose for every* $r \in \{1, \ldots, n-k-1\}$*, the forward difference* $\delta_\gamma(r) = g_\gamma(r+1) - g_\gamma(r)$ *is non-decreasing in* $\gamma$*. Then* $r^*(\gamma)$ *is non-increasing in* $\gamma$ *in the strong set order. In particular, for* $\gamma' \geq \gamma$*,* $min\, r^*(\gamma') \leq min\, r^*(\gamma)$ *and* $max\, r^*(\gamma') \leq max\, r^*(\gamma)$.

The condition states that higher thresholds become relatively more costly as load sharing intensifies. It is not implied by the model primitives in general, because $\gamma$ affects both the cycle cost and the cycle length in (19). Stronger load sharing shortens cycles, which raises the cost rate, but it can also reduce shortfall costs, which lowers it. We therefore verify the condition numerically by computing the forward differences $\delta_\gamma(r)$ on the grid $\gamma \in \{0, 0.05, \ldots, 2\}$; it holds for every $r$ on this grid. Because each $\delta_\gamma(r)$ is monotone in $\gamma$, the grid also brackets the values of $\gamma$ at which $r^*(\gamma)$ switches (Fig. 4).

## 3.8 Imperfect Repair

In many engineering settings, maintenance does not fully restore component condition. Residual degradation, defects introduced during disassembly, and workmanship variability can leave some components partially deteriorated. This section extends the model to imperfect repair through a Markov renewal formulation in which the post-maintenance state is random. The perfect-repair model of Sections 3.1–3.6 is recovered as a special case.

### 3.8.1 Imperfect Repair Model

Maintenance is triggered on entry into $B_r$, at some state $(r, j)$. CM is applied to the $r$ failed components and PM to the $j$ degraded components, with imperfect restoration:

- a failed component is restored to healthy with probability $p_F \in (0,1]$, and to degraded otherwise (with probability $1 - p_F$);
- a degraded component is restored to healthy with probability $p_D \in (0,1]$, and remains degraded otherwise (with probability $1 - p_D$).

Because CM is applied to every failed component, no component remains failed after maintenance ($I^+ = 0$); only the restoration quality is uncertain. The post-maintenance state is $X^+ = (0, J^+)$ , with

$$J^+ = A + B, \qquad A \sim \text{Bin}(r, 1 - p_F), \qquad B \sim \text{Bin}(j, 1 - p_D), \qquad A, B \text{ independent} \tag{23}$$

Here $A$ counts failed components restored only to the degraded state, and $B$ counts degraded components that remain degraded. Since $J^+ \leq r + j \leq n$, post-maintenance states lie in $\{(0, j'): 0 \leq j' \leq n\}$. Perfect repair ($p_F = p_D = 1$), gives $X^+ = (0,0)$ almost surely.

### 3.8.2 Repair Kernel and Post-Maintenance Markov Chain

Under imperfect repair, the system no longer returns to a single deterministic post-maintenance state after each maintenance action. The post-maintenance state belongs to the set $\mathcal{S}_r^+ = \{(0, j'): 0 \leq j' \leq n\}$ and its distribution depends on the triggering state $(r, j)$. Let $K_r(j, j')$ denote the imperfect-repair kernel, the probability that the post-maintenance degraded count equals $j'$ given that maintenance was triggered at $(r, j)$, as $K_r(j, j') = \Pr\{J^+ = j' \mid X(\tau_r) = (r, j)\}$. From (23), it is the convolution of the two binomial distributions:

$$K_r(j, j') = \sum_{a=\max(0,\, j'-j)}^{\min(r,\, j')} \binom{r}{a} (1 - p_F)^a p_F^{r-a} \binom{j}{j'-a} (1 - p_D)^{j'-a} p_D^{j-(j'-a)} \tag{24}$$

For a cycle starting from $(0, j_0)$, let ${\pi^{(r)}}_{j|j_0} = \Pr\{X(\tau_r) = (r, j) \mid X(0) = (0, j_0)\}$ be the triggering-state distribution. It is obtained from (16)–(17) with starting state $(0, j_0)$ in place of $(0,0)$. Composing the triggering distribution with the repair kernel gives the transition probabilities of the post-maintenance degraded count:

$$P_r(j_0, j') = \sum_{j=0}^{n-r} \pi_{j|j_0}^{(r)} K_r(j, j') \tag{25}$$

Under a fixed threshold $r$, the sequence of post-maintenance degraded counts $J_0^+, J_1^+, J_2^+, \ldots$ is therefore a discrete-time Markov chain on $\{0, 1, \ldots, n\}$ with transition matrix $P_r$. The overall process is a Markov renewal process: it regenerates at each maintenance completion, but cycle characteristics depend on the random restart state.

Since $K_r(j, 0) = p_F^r p_D^j > 0$ for every $j$, state 0 is reachable in one step from every state. Therefore, $P_r$ has a single recurrent class, which is aperiodic because $P_r(0,0) > 0$. It follows that $P_r$ admits a unique stationary distribution $\mu_r$ for all $p_F, p_D \in (0,1]$:

$$\mu_r(j') = \sum_{j_0} \mu_r(j_0) \; P_r(j_0, j'), \qquad \sum_{j'} \mu_r(j') = 1 \tag{26}$$

where $\mu_r(j')$ is the long-run proportion of cycles that start from $(0, j')$. Under perfect repair, $K_r(j, 0) = 1$ and $\mu_r(0) = 1$, which recovers the deterministic restart at $(0,0)$.

### 3.8.3 Cycle Evaluation and Long-Run Cost Rate

Each cycle under threshold $r$ starts from a random state $(0, j_0)$. For each $j_0$, $m(0, j_0)$ and $u(0, j_0)$ are given by (11) and (15); the backward recursion of Section 3.6 already returns them for every starting state. The expected maintenance cost of a cycle starting from $(0, j_0)$ follows from (18):

$$C_{\text{maint}}(r \mid j_0) = C_0 + C_F \, r + C_D \sum_{j=0}^{n-r} j \, \pi_{j|j_0}^{(r)} \tag{27}$$

Averaging over the stationary restart distribution gives the expected cycle length and expected cycle cost:

$$E[L_r] = \sum_{j_0} \mu_r(j_0) \; m(0, j_0), \qquad E[C_r] = \sum_{j_0} \mu_r(j_0)[u(0, j_0) + C_{\text{maint}}(r \mid j_0)] \tag{28}$$

By the Markov renewal–reward theorem, the long-run expected average cost rate under imperfect repair is

$$g(r) = \frac{E[C_r]}{E[L_r]} = \frac{\sum_{j_0} \mu_r(j_0) \, u(0, j_0) + C_0 + r \, C_F \; + \; C_D \sum_{j_0} \mu_r(j_0) \sum_{j=0}^{n-r} j \, {\pi^{(r)}}_{j|j_0}}{\sum_{j_0} \mu_r(j_0) \; m(0, j_0)} \tag{29}$$

and $r^*$ is again obtained by exhaustive search over $r \in \{1, \ldots, n - k\}$. Equation (29) is the exact analytical counterpart of the perfect-repair cost-rate formula (19). Setting $p_F = p_D = 1$ gives $\mu_r(0) = 1$ and reduces (29) to (19). Under imperfect repair, some cycles begin from a partially degraded state, which typically shortens cycles and raises the long-run maintenance frequency. Section 4 quantifies this effect and its implications for $r^*$.

## 3.9 Generalization to $M$ Component States

The three-state model is the minimal multi-state representation that captures both gradual deterioration and abrupt failure and is widely adopted in the reliability literature (Zhang, J. et al., 2016). A two-state (working/failed) model cannot distinguish preventive from corrective maintenance opportunities. The framework extends directly to $M$ component states $\{0, 1, \ldots, M-1\}$ ordered from fully healthy (state 0) to failed (state $M-1$). The system state becomes the count vector

$$s = (N_1, N_2, \ldots, N_{M-1}) \tag{30}$$

where $N_l$ is the number of components in state $l$ and $N_0 = n - \sum_{l \geq 1} N_l$ . Sojourn times remain exponential, so the CTMC structure is preserved. A one-step transition from state $l$ to state $l + 1$ occurs at rate

$$q_{s,\, s-e_l+e_{l+1}} = N_l \, \lambda_{l,l+1} \, \phi_l(N_{M-1}) \tag{31}$$

where $\lambda_{l,l+1}$ is the baseline rate, $\phi_l$ is the load-sharing acceleration factor for components in state $l$, and $e_l$ is the $l$-th unit vector, with $e_0 \equiv 0$. Transitions that skip states, such as abrupt failure, are added analogously. The state space has $\binom{n+M-1}{M-1}$ elements. It is finite and polynomial in $n$ for fixed $M$. Every transition increases $\sum_l l \, N_l$, so the embedded chain remains acyclic, and the first-passage systems for $m$, $u$ and the triggering distribution are solved by the same backward recursion. The threshold policy triggers when $N_{M-1} \geq r$, and the cost structure extends by assigning a PM cost to each intermediate state. This extension also addresses the representation of wear-out discussed in Section 2.2. The threshold policy acts only on the failed count, so the intermediate states need not be observable between maintenance epochs. They can be unobserved degradation phases, introduced to match the component lifetime distribution. As phases are added, the minimum attainable lifetime coefficient of variation falls as $1/\sqrt{M-1}$. We use $M = 3$ throughout for clarity of exposition.

## 3.10 Robustness to Maintenance Duration and Imperfect Monitoring

### 3.10.1 Maintenance duration (Assumption A5)

Suppose the $l$-th maintenance takes a random time $M_l$ , where the durations $M_1, M_2, \ldots$ are i.i.d. with finite mean $E[M]$ and are independent of the deterioration process. During maintenance the system output drops to $\Pi_M$, which is zero if the system is taken offline. Downtime cost therefore accrues at rate $c_d = \alpha(D - \Pi_M)^+$. Let $C(r)$ and $T(r)$ be the expected cycle cost and expected cycle length of the instantaneous model (Section 3.7.1) and let $g^* = \min_r C(r)/T(r)$. By the renewal–reward theorem, the cost rate with maintenance duration is

$$g_M(r) = \frac{C(r) + c_d \, E[M]}{T(r) + E[M]} \tag{32}$$

**Proposition 4 (Effect of maintenance duration).** *Under perfect repair:*

- *(a) $g_M(r)$ depends on the distribution of $M$ only through $E[M]$. The variance and shape of the duration distribution affect neither the long-run cost rate nor the optimal threshold.*
- *(b) If $c_d = g^*$, the optimal threshold is unchanged: $r_M^* = r^*$.*
- *(c) If $c_d > g^*$, then $r_M^* \geq r^*$. If $c_d < g^*$ , then $r_M^* \leq r^*$.*

In practice, when downtime is more costly than the optimal operating cost rate, longer maintenance favors fewer, later interventions. This is typical when maintenance takes the system offline under a demand commitment. Duration variability does matter for finite-horizon risk measures, such as the probability of an extended outage within a contract period, but these lie outside the long-run average criterion. Each maintenance period is a block of time charged at rate $c_d$, and a lower threshold means more such blocks per unit time; If downtime is cheaper than the optimal operating cost rate, maintenance time lowers the average, so more frequent intervention pays and $r^*$moves earlier. If downtime is more expensive, fewer maintenance periods are preferable and $r^*$ moves later. If the two rates are equal, maintenance time is neutral, and the threshold does not change. If the duration depends on the workload, for example $E[\,M \mid r\,] = m_0 + m_F r + m_D E[J_r]$, Eq. (32) holds with $E[M]$ replaced by $E[\,M \mid r\,]$. Part (a) still holds, but parts (b) and (c) need not. Parts (a) and (b) extend to imperfect repair, with $C(r)$ and $T(r)$ replaced by their stationary averages under the Markov renewal formulation.

### 3.10.2 Delayed detection, misclassification and the perfect-information benchmark (Assumption A6)

The threshold policy decides when to intervene using the failed count $i$. Its information requirements therefore separate into two parts with very different consequences.

**Misclassification of degraded components.** Between maintenance epochs, the policy never uses the distinction between healthy and degraded components. The trigger depends on $i$, and the shortfall cost accrues from the true state regardless of what is observed. Errors in classifying healthy versus degraded components therefore leave the timing of maintenance, and hence $g(r)$ and $r^*$, unchanged.

Such errors matter only at the maintenance epoch, and only if the crew relies on sensor classification to decide which units receive preventive maintenance. Two effects are possible:

- A degraded unit missed with probability $\varepsilon_m$ remains degraded, which is equivalent to unsuccessful preventive maintenance. It is captured by the imperfect-repair model of Section 3.8 with an effective restoration probability $p_D^{\text{eff}} = p_D(1 - \varepsilon_m)$.
- A healthy unit wrongly flagged with probability $\varepsilon_f$ receives unnecessary preventive maintenance. This adds an expected cost of $C_D\,\varepsilon_f\,(n - r - E[J_r])$ per cycle.

Both effects are evaluated exactly with quantities already computed in Section 3.

**Delayed or periodic failure detection.** Errors in observing $i$ matter more. Suppose failures are detected only at periodic inspections every $\delta$ time units. Maintenance is then triggered at the first inspection at which $i \geq r$. The triggering state spreads over $i \geq r$, the system can enter the failure set between inspections, and a failure penalty must be added to the cycle cost. This case is analyzed with the $\delta$-step transition matrix $P(\delta) = \exp(Q\delta)$, where $Q$ is the generator of Section 3, in place of the embedded jump chain. The first-passage and renewal–reward structure is retained, and the continuous-monitoring model is recovered as $\delta \to 0$. Longer detection delays are expected to call for a lower threshold, which preserves a buffer of non-failed components against failures that occur before the next inspection.

**Role of the perfect-information benchmark.** The optimal cost rate $g(r^*)$ is what the threshold policy achieves when failures are detected immediately. For any less complete monitoring arrangement, the difference $g_{\text{obs}} - g(r^*)$ measures the economic cost of imperfect information relative to immediate detection. It is therefore a direct guide to whether investment in faster or more reliable failure detection is worthwhile. The analysis above shows that, for threshold policies, this value comes from the speed and reliability of failure detection rather than from fine-grained health classification. Richer policies that act on the degraded count, such as state-dependent policies with separate preventive and corrective actions, do depend on degraded-state information. Their analysis under partial observability requires a POMDP formulation, which we leave for future work.

## 4. Numerical Results and Discussion

We illustrate the framework on a 30-turbine wind farm operating under a power purchase agreement (PPA). Section 4.1 describes the case. Section 4.2 presents the optimal threshold under perfect repair and compares it with the best periodic policy. Section 4.3 examines how load sharing shapes the policy and what it costs to ignore it. Section 4.4 analyzes sensitivity to demand and cost parameters, and Section 4.5 extends the analysis to imperfect repair.

## 4.1 Case Description

We consider a wind farm of $n = 30$ turbines operating under a PPA that requires delivery of $D = 15$ MW. The farm remains functional while at least $k = 15$ turbines are non-failed, so admissible thresholds satisfy $r \leq n - k = 15$. Each turbine has three states: healthy (producing 1.0 MW), degraded (producing 0.7 MW, for example, a developing gearbox fault, blade erosion or pitch-control inefficiency) and failed (producing 0 MW). Farm production rate in state $(i,j)$ is $\Pi(i,j) = (30 - i - j) + 0.7j$ MW, therefore shortfall begins once $i + 0.3j > 15$. At full capacity the farm delivers 30 MW, twice the contracted demand. The baseline transition rates are $\lambda_{01} = 0.06$, $\lambda_{02} = 0.002$, $\lambda_{12} = 0.08$ per month. Under nominal load: a healthy turbine remains healthy for $1/(\lambda_{01} + \lambda_{02}) \approx 16.1$ months on average; a degraded turbine fails after a further $1/\lambda_{12} = 12.5$ months on average; abrupt failures (lightning strike, blade fracture, transformer fault) occur at a rate of one per 500 turbine-months. In a wind farm, load redistribution is operational rather than mechanical. When turbines are unavailable, the operator meets the PPA by running the remaining turbines in up-rated or power-boost modes. This raises fatigue loading on the surviving turbines. The load-sensitivity exponents are $(\gamma_H, \gamma_D, \gamma_F) = (1.0, 1.5, 1.2)$. Overloading thus has the strongest effect on turbines that already carry a developing fault, a weaker effect on abrupt failure, and the weakest effect on the onset of degradation. Maintenance interventions incur a setup cost $C_0 = \$40\text{K}$ (crew, vessel, logistics); corrective cost $C_F = \$80\text{K}$ per failed turbine (major component exchange); preventive cost $C_D = \$50\text{K}$ per degraded turbine. The corrective-to-preventive ratio $C_F/C_D = 1.6$ reflects the premium for unplanned repairs. Unmet demand is penalized at $\alpha = \$20K$ per MW per month. All parameters are listed in Table 1.

***Table 1.*** *Model parameters (n = 30, k = 15).*

| Parameter | Description | Value | Unit |
| --- | --- | --- | --- |
| $\lambda_{01}, \lambda_{12}, \lambda_{02}$ | Healthy → degraded, degraded → failed, Healthy → failed rate | 0.06, 0.08, 0.002 | Per month |
| $\gamma_H, \gamma_D, \gamma_F$ | Load sensitivity exponents | 1.0, 1.5, 1.2 | — |
| $P_0, P_1$ | Output of a healthy / degraded turbine | 1.0, 0.7 | MW |
| $D$ | Contracted demand | 15 | MW |
| $\alpha$ | Penalty per unit unmet demand | 20 | $K per MW-month |
| $C_0, C_F, C_D$ | Setup; corrective per failed turbine; preventive per degraded turbine | 40, 80, 50 | $K |

## 4.2 Optimal Threshold under Perfect Repair

For each admissible $r \in \{1, \ldots, 15\}$, we solve (11), (15) and (16)–(17) and evaluate $g(r)$ from (19) and $\psi(r)$ from (22). Table 2 reports the results. The cost rate is minimized at $r^* = 12$, with $g^* = \$93.39\text{K}$ per month, about $3.1K per turbine per month. The optimum follows the first-order rule of Proposition 2. For $r \leq 11$, the marginal cost rate of deferral is below the average cost rate, $\psi(r) < g(r)$, so postponing

maintenance lowers $g$. At $r = 12$ it first exceeds it ($95.73 > 93.39$). $\psi$ is non-decreasing from $r = 12$ onward, so $g$ is unimodal (Fig. 3). $\psi$ is not monotone everywhere: it dips slightly for $r \leq 4$. The reason is that the increase in the expected preventive workload, $E[J_{r+1}] - E[J_r]$, shrinks as $r$ grows. This does not affect unimodality, which requires monotonicity only beyond $r^*$ (Proposition 2(b)). The same holds in all 45 configurations analyzed in this section: $\psi$ is non-decreasing beyond $\hat{r}$, so $g$ is unimodal and $r^* = \hat{r}$ in every case. Three cost components shape this profile:

- **Cycle length.** $m(0,0)$ increases from 3.20 to 17.02 months, spreading the setup cost over longer cycles.
- **Maintenance workload.** The corrective cost $r \cdot C_F$ grows linearly in $r$. The expected number of degraded turbines at the trigger, $E[J_r]$, peaks at $r = 7$ and then declines, because degraded turbines increasingly fail before maintenance is triggered.
- **Shortfall.** The operating cost $u(0,0)$ is negligible for $r \leq 10$, emerges at $r = 11$, and reaches \$23.34K per cycle at $r = 15$, as the system approaches the failure boundary.

***Table 2.*** *Performance of selected thresholds under perfect repair ($n = 30$, $k = 15$). $\psi(r)$ is the marginal cost rate of deferring maintenance from $r$ to $r + 1$ (Proposition 2). Bold: optimal threshold.*

| $r$ | $m(0,0)$ | $u(0,0)$ | $E[J_r]$ | $C_{\text{maint}}(r)$ | $g(r)$ | $\psi(r)$ |
|---|---|---|---|---|---|---|
| 1 | 3.2030 | 0.0000 | 4.3155 | 335.777 | 104.831 | 90.613 |
| 4 | 7.8748 | 0.0000 | 7.9238 | 756.188 | 96.027 | 89.227 |
| 7 | 11.0119 | 0.0000 | 8.7313 | 1036.567 | 94.131 | 90.028 |
| 10 | 13.5543 | 0.0000 | 8.5391 | 1266.957 | 93.473 | 92.147 |
| 11 | 14.3136 | 0.0007 | 8.3385 | 1336.925 | 93.402 | 93.202 |
| **12** | **15.0370** | **0.0585** | **8.0857** | **1404.285** | **93.393** | **95.734** |
| 13 | 15.7276 | 1.0909 | 7.7875 | 1469.373 | 93.495 | 105.054 |
| 14 | 16.3883 | 7.4012 | 7.4493 | 1532.466 | 93.961 | 122.114 |
| 15 | 17.0211 | 23.3422 | 7.0759 | 1593.796 | 95.008 | — |

**Comparison with periodic maintenance.** We also compare the threshold policy with the best periodic (time-based) policy, which makes no use of condition information between visits. A maintenance visit takes place every $T$ months. At each visit, all failed turbines receive corrective maintenance, and all degraded turbines receive preventive maintenance. If the farm falls below $k$ non-failed turbines before the next visit, the system has failed. Emergency maintenance then restores it immediately, at the usual repair cost plus a failure penalty $C_{\text{fail}}$. The next visit is then scheduled $T$ months later. Because the schedule restarts after every intervention, this is also the classical age-based replacement policy applied at the system level, with age measured from the last maintenance. We set $C_{\text{fail}}$ to $1M to represent contractual breach and emergency mobilization. The interval $T$ is optimized, and the cost rate is computed exactly from the transient distribution $\exp(Qt)$ of the CTMC. The best periodic policy visits every $T^* = 10.6$ months and costs $94.96K per month, so the threshold policy reduces the cost rate by 1.6%. This holds even though 0.3% of the periodic policy's cycles still end in system failure. The periodic policy can limit failures only by visiting more often. As $C_{\text{fail}}$ rises from 0 to $5M, its optimal interval falls from 13.1 to 9.6 months, and the saving of the threshold policy grows from 0.8% to 2.2%. The CBM threshold policy never lets the system fail, so its optimal threshold and cost rate do not depend on $C_{\text{fail}}$, a penalty that is difficult to estimate in practice. Table 4 extends this comparison across demand levels (Section 4.4.1).

**Maintenance duration.** At the optimum, cycles last about 15 months. For mean maintenance durations of up to two weeks and downtime cost rates between 0 and $300K per month (the upper value, $\alpha D$, corresponds to taking the whole farm offline), applying the instantaneous-model threshold $r^* = 12$ costs at most 0.4% more than re-optimizing with duration included (Proposition 4). Assumption A5 is therefore not restrictive for this system.

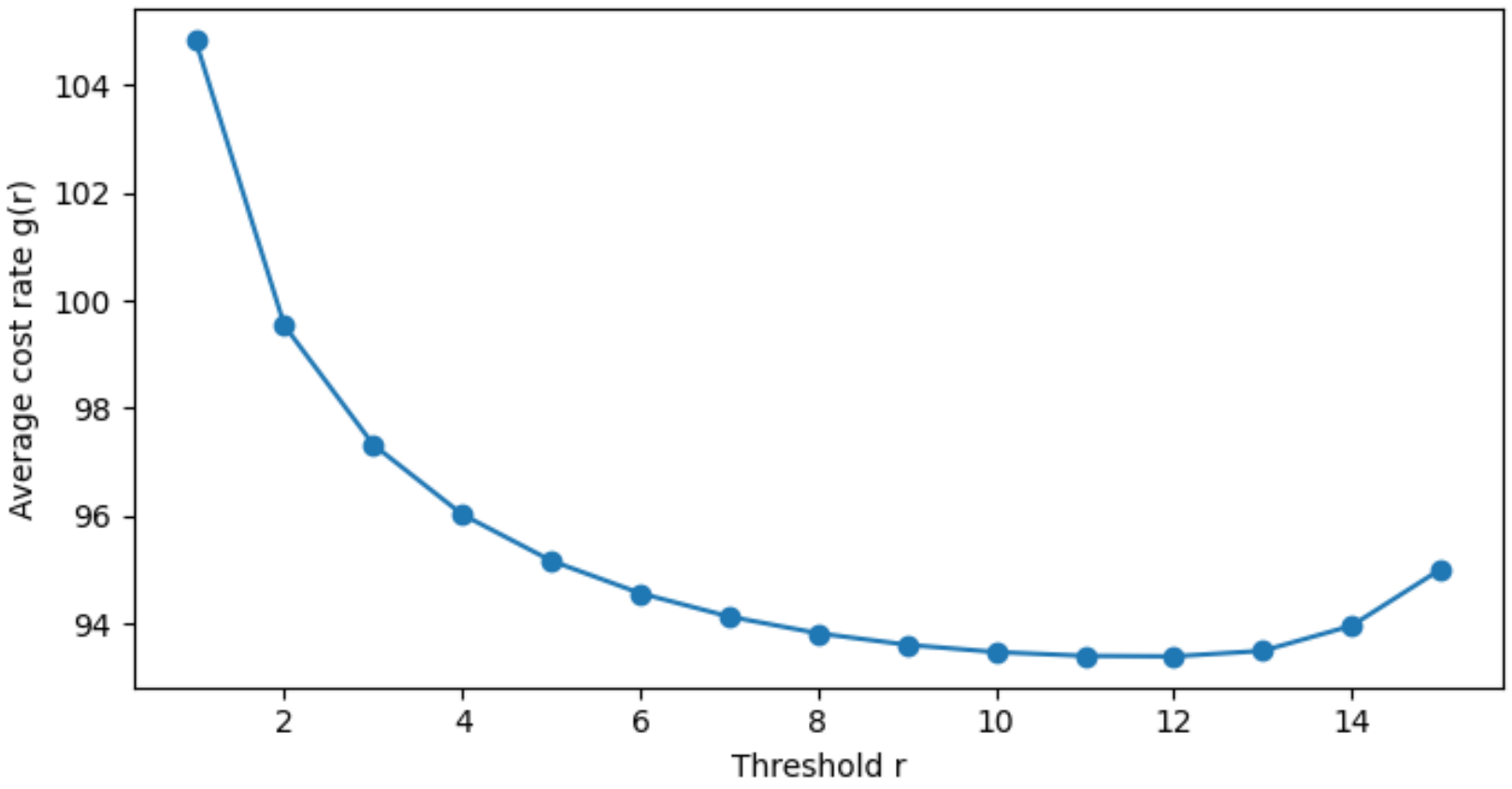

***Figure 3.*** *Long-run average cost rate g(r) versus threshold r under perfect repair (n = 30, k = 15). The curve is unimodal with minimum at* $r^* = 12$.

## 4.3 Effect of Load Sharing

### 4.3.1 Load-sharing intensity

Table 3 varies a common exponent $\gamma = \gamma_H = \gamma_D = \gamma_F$. The base case, with exponents $(1.0,1.5,1.2)$, behaves similarly to $\gamma = 1.25$. Three regimes emerge:

- **Weak load sharing ($\gamma \leq 0.75$).** $r^* = 14$ throughout, with long cycles ($m(0,0)$ of 18.4–21.6 months) and substantial shortfall per cycle ($14.9K–22.7K).
- **Moderate load sharing ($1.0 \leq \gamma \leq 1.25$).** The threshold moves to $r^* = 13$ and then 12. Shortfall drops sharply, because shorter cycles prevent prolonged operation in heavily degraded states.
- **Strong load sharing ($\gamma \geq 1.5$).** Accelerating failures dominate, and the threshold falls to $r^* = 7$ at $\gamma = 1.5$ and to $r^* = 4$ at $\gamma = 2$.

The shortfall cost $u(0,0)$ falls as $\gamma$ increases and eventually vanishes. Stronger load sharing makes heavily degraded states short-lived because failures arrive faster and trigger maintenance sooner, which pre-empts prolonged shortfall. The optimal cost rate nonetheless rises monotonically, from 73.86 to 99.22, because maintenance becomes more frequent. The optimal threshold $r^*(\gamma)$ is non-increasing, as predicted by Proposition 3. Its condition, that the forward differences of $g_\gamma(r)$ are non-decreasing in $\gamma$, holds on the grid $\gamma \in \{0,0.05,\ldots,2\}$. Fig. 4 shows the switching points.

***Table 3.** Sensitivity to load-sharing intensity (common exponent $\gamma$). Last column: excess cost of applying the threshold $r = 14$ which is optimal when load sharing is ignored ($\gamma = 0$).*

| $\gamma$ | $r^*$ | $g^*$ | $u(0,0)^*$ | $m(0,0)^*$ | Excess cost of $r = 14$ (%) |
|---|---|---|---|---|---|
| *0.00* | 14 | 73.862 | 22.656 | 21.572 | 0.0 |
| *0.25* | 14 | 77.948 | 19.709 | 20.403 | 0.0 |
| *0.50* | 14 | 82.108 | 17.145 | 19.338 | 0.0 |
| *0.75* | 14 | 86.333 | 14.916 | 18.366 | 0.0 |
| *1.00* | 13 | 90.330 | 2.351 | 16.681 | 0.3 |
| *1.25* | 12 | 94.164 | 0.140 | 15.253 | 0.8 |
| *1.50* | 7 | 96.656 | 0.000 | 10.881 | 2.7 |
| *1.75* | 5 | 98.155 | 0.000 | 8.830 | 5.6 |
| *2.00* | 4 | 99.224 | 0.000 | 7.683 | 8.9 |

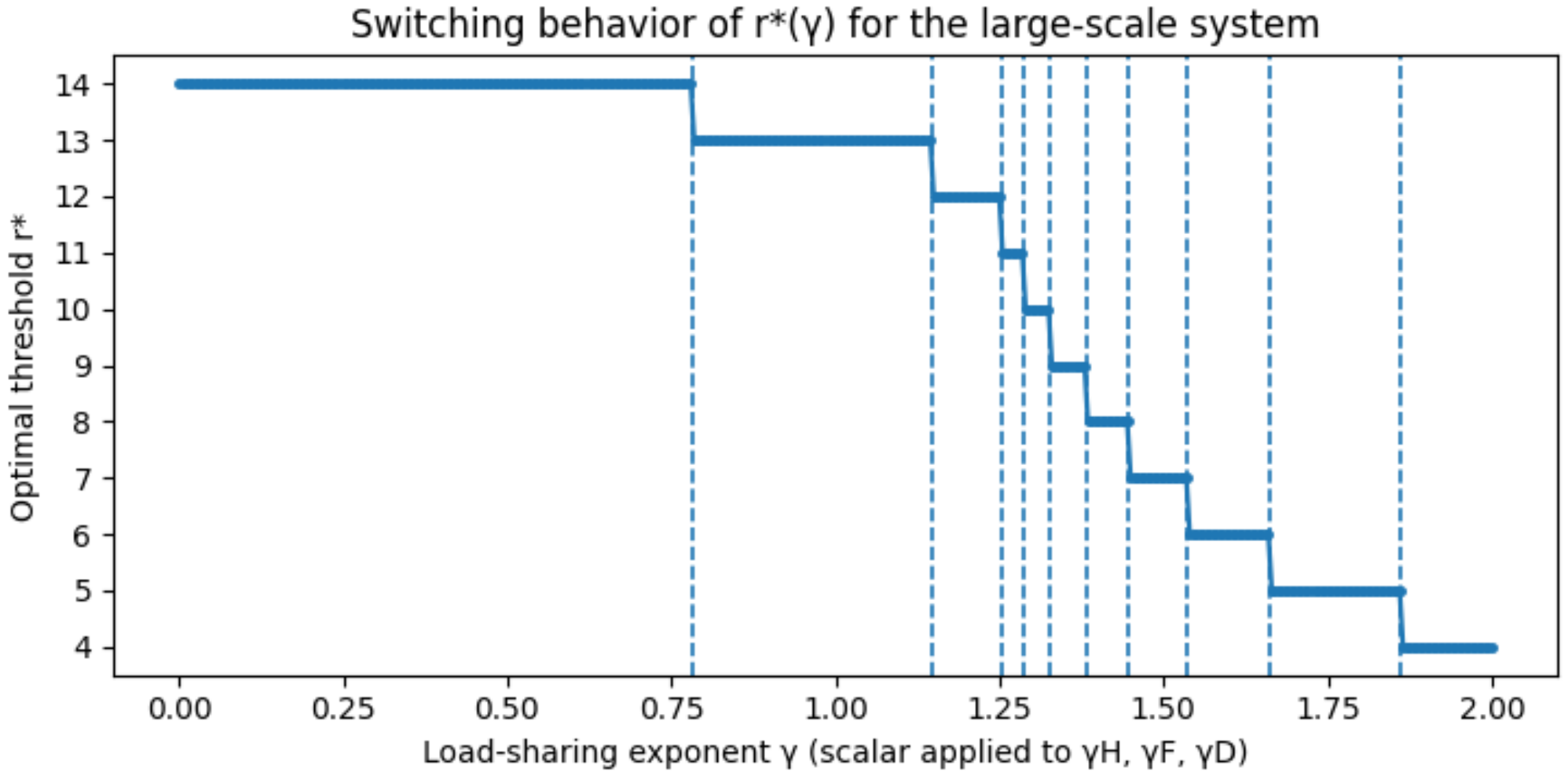

***Figure 4**. Optimal threshold $r^*(\gamma)$ as a function of load-sharing exponent $\gamma$. Dashed vertical lines mark switching points where competing thresholds cross. The stepwise non-increasing pattern agrees with Proposition 3.*

### 4.3.2 Cost of ignoring load sharing

To isolate the effect of load-sharing, we compare the baseline model with a benchmark in which $\varphi(i) \equiv 1$, which is the $\gamma = 0$ row of Table 3. Without acceleration, deferring maintenance remains attractive over a wider range of thresholds. The benchmark therefore recommends $r^* = 14$, compared with $r^* = 12$ under load sharing (Fig. 5). Ignoring load sharing has two consequences:

- **Cost forecasting.** The benchmark predicts $g^* = 73.86$. If its threshold $r = 14$ is implemented on the actual system, the realized cost rate is 93.96. The benchmark therefore underestimates the long-run cost by 21%, an error that matters directly for O&M budgeting and for pricing the PPA.

- **Threshold error.** In the base case, using $r = 14$ instead of $r^* = 12$ costs only 0.6%. The penalty grows with load-sharing intensity, reaching 2.7% at $\gamma = 1.5$ and 8.9% at $\gamma = 2$ (last column of Table 3).

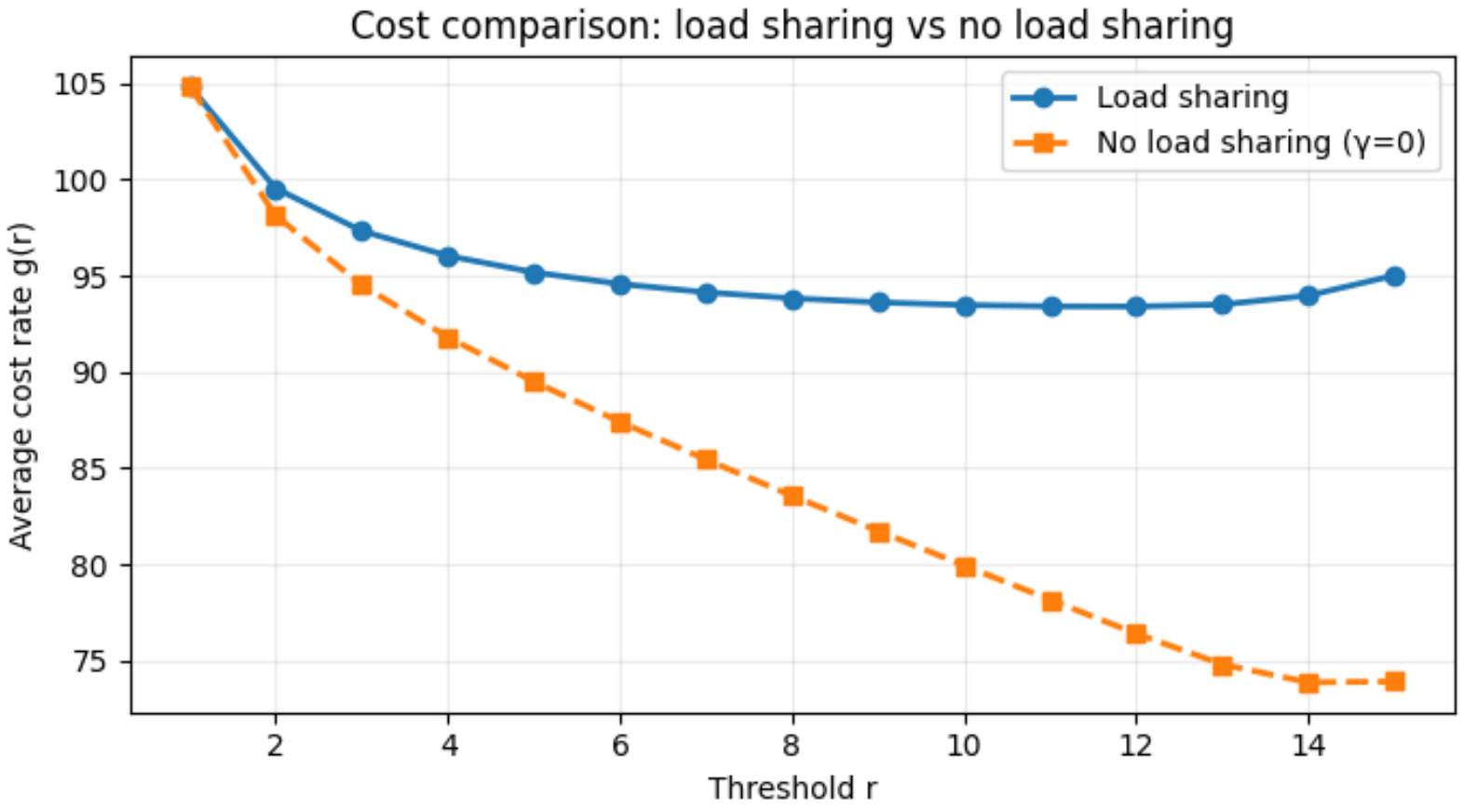

***Figure 5.*** *Long-run average cost rate g(r) under load-sharing dynamics (solid, r* = 12) and the non-load-sharing benchmark (dashed, r* = 14). Load sharing steepens the cost curve and shifts the optimum toward earlier intervention.*

## 4.4 Sensitivity to Economic Parameters

### 4.4.1 Demand Effect

Table 4 reports the optimal policy as demand increases from 15 to 27 MW. The optimal threshold is non-increasing, from $r^* = 12$ to $r^* = 2$, and $g^*$ rises by 8.6%. Higher demand means that production shortfall emerges earlier in the deterioration process, which forces earlier intervention. At optimum, shortfall stays small, below 2.2% of $g^*$ in every case, because the policy adapts by intervening before shortfall accumulates. The value of this adaptation is large. Keeping the base threshold $r = 12$ raises the cost rate by 8.7% when demand increases to 20 MW, and by 62.7% at 27 MW (fifth column). The threshold should therefore be re-optimized whenever the contracted demand changes. To quantify the value of condition-based triggering, Table 4 also compares the threshold policy with the periodic benchmark of Section 4.2 at each demand level. The threshold policy is cheaper at every level, and its saving rises from 1.6% at $D = 15$ MW to 2.3% at $D = 27$ MW, because a fixed calendar cannot adapt the timing of maintenance to how quickly failures and shortfall accumulate.

***Table 4**. Sensitivity to demand D.*

| $D$(MW) | $r^*$ | $g^*$ | $u(0,0)^*$ | Excess cost of $r = 12$ (%) | Periodic $T^*$ (months) | CBM saving (%) |
|---|---|---|---|---|---|---|
| 15.0 | 12 | 93.393 | 0.059 | 0.0 | 10.6 | 1.6 |
| 17.0 | 10 | 93.485 | 0.164 | 0.7 | 10.4 | 1.7 |
| 19.0 | 8 | 93.848 | 0.305 | 4.9 | 9.9 | 1.7 |
| 20.0 | 8 | 94.128 | 3.643 | 8.7 | 9.4 | 1.7 |
| 22.0 | 6 | 94.968 | 4.053 | 19.6 | 8.3 | 2.0 |
| 24.0 | 4 | 96.458 | 3.393 | 34.8 | 6.8 | 2.2 |

| $D$ **(MW)** | $r^*$ | $g^*$ | $u(0,0)^*$ | Excess cost of $r = 12$ (%) | Periodic $T^*$ (months) | CBM saving (%) |
|---|---|---|---|---|---|---|
| 26.0 | 3 | 99.442 | 13.996 | 52.7 | 5.3 | 2.1 |
| 27.0 | 2 | 101.452 | 9.804 | 62.7 | 4.5 | 2.3 |

### 4.4.2 Cost parameters

Table 5 varies $C_0$, $C_F$, $C_D$ and $\alpha$ one at a time, from 0.5 to 2 times their base values, with all other parameters held fixed. Two findings emerge:

**(a). $C_0$ and $\alpha$ have little influence.** A higher setup cost favors slightly longer cycles, but $r^*$ stays between 10 and 13 and $g^*$ changes by at most 2.8%. The shortfall penalty has no visible effect over this range: the optimal policy already avoids almost all shortfall, so the penalty rate barely matters.

**(b). The corrective and preventive costs dominate, and they act in opposite directions.** A higher $C_F$ moves maintenance earlier, while a higher $C_D$ moves it later. The threshold effectively sets the mix of preventive and corrective work:

- with $r = 1$, maintenance services 1.35 degraded turbines and 0.31 failed turbines per month;
- with $r = 12$, it services 0.54 degraded and 0.80 failed turbines per month, because more degraded turbines fail before the trigger.

The ratio $C_F/C_D$ prices this trade-off. With $C_D$ fixed, $r^* = 12$ is optimal only for $C_F/C_D \in [1.53,1.61)$. The threshold falls to $r^* = 2$ at $C_F/C_D = 2.31$, and rises to 14 for $C_F/C_D \in [0.83,1.27)$ and to 15 below 0.83.

***Table 5**. Sensitivity to cost parameters. Each entry gives $r^*$ / percentage change in $g^*$ relative to the base case / percentage excess cost of keeping the base threshold $r = 12$. Base case: $r^* = 12, g^* = 93.39$.*

| Parameter (base) | ×0.5 | ×0.75 | ×1.25 | ×1.5 | ×2.0 |
|---|---|---|---|---|---|
| $C_0$ (40) | 10 / −1.5 / 0.1 | 11 / −0.7 / 0.0 | 12 / +0.7 / 0.0 | 12 / +1.4 / 0.0 | 13 / +2.8 / 0.0 |
| $C_F$ (80) | 15 / −36.0 / 2.9 | 14 / −17.7 / 0.7 | 4 / +13.7 / 3.0 | 2 / +23.3 / 8.8 | 1 / +39.0 / 21.1 |
| $C_D$ (50) | 2 / −25.7 / 15.3 | 4 / −10.6 / 3.9 | 14 / +6.7 / 0.5 | 14 / +12.8 / 1.4 | 15 / +24.0 / 3.9 |
| $\alpha$ (20) | 12 / 0.0 / 0.0 | 12 / 0.0 / 0.0 | 12 / 0.0 / 0.0 | 12 / 0.0 / 0.0 | 12 / 0.0 / 0.0 |

## 4.5 Imperfect Repair

We now relax the perfect-repair assumption and evaluate policy performance under the Markov renewal formulation of Section 3.8. For each threshold $r$, the backward recursion of Section 3.6 returns $m(0,j_0)$, $u(0,j_0)$ and $\pi^{(r)}_{\cdot|j_0}$ for every restart state. The stationary distribution $\mu_r$ is then computed from (25)–(26), and the cost rate from (29). Table 6 reports the optimal policy for all nine combinations of $p_F, p_D \in \{0.6,0.8,1.0\}$.

***Table 6**. Optimal policy under imperfect repair for $p_F, p_D \in \{0.6, 0.8, 1.0\}$. $\bar{m}$, $\bar{u}$ and $\bar{C}_{\text{maint}}$ are stationary cycle averages at $r^*$.*

| $p_F$ | $p_D$ | $r^*$ | $g^*$ | Increase vs. perfect (%) | $\bar{m}_{r^*}$ | $\bar{u}_{r^*}$ | $\bar{C}_{\text{maint},r^*}$ |
|---|---|---|---|---|---|---|---|
| 1.0 | 1.0 | 12 | 93.39 | 0.0 | 15.04 | 0.06 | 1404.3 |
| 1.0 | 0.8 | 13 | 98.63 | 5.6 | 14.92 | 1.11 | 1470.3 |
| 1.0 | 0.6 | 14 | 103.93 | 11.3 | 14.84 | 7.55 | 1534.8 |
| 0.8 | 1.0 | 7 | 100.84 | 8.0 | 10.30 | 0.00 | 1038.6 |
| 0.8 | 0.8 | 13 | 108.58 | 16.3 | 13.59 | 1.18 | 1474.6 |
| 0.8 | 0.6 | 14 | 115.50 | 23.7 | 13.41 | 7.97 | 1541.3 |
| 0.6 | 1.0 | 4 | 107.39 | 15.0 | 7.08 | 0.00 | 760.8 |
| 0.6 | 0.8 | 9 | 119.89 | 28.4 | 10.09 | 0.00 | 1210.0 |
| 0.6 | 0.6 | 13 | 129.75 | 38.9 | 11.51 | 1.50 | 1492.3 |

### 4.5.1 Moderate imperfect repair ($p_F = p_D = 0.8$)

With 80% restoration success, the optimal threshold rises by one, to $r^* = 13$, and $g^* = 108.58$, which is 16.3% above the perfect-repair minimum. Cycles are shorter (13.59 versus 15.04 months), because about one in five serviced turbines restarts in the degraded state. The restart distribution $\mu_{13}$ has a mean of 4.2 degraded turbines and places 58% of its mass on 3–5 degraded turbines. A fully healthy restart occurs in only 1.1% of cycles. This non-degenerate restart distribution is why the Markov renewal formulation is needed. Maintenance cost per cycle rises by only 5.0%. Most of the increase in $g^*$ therefore comes from shorter cycles rather than from more expensive maintenance interventions. The one-step upward shift in the threshold is consistent with the first-order rule of Proposition 2. Imperfect repair raises the average cost rate $g$, so deferral remains worthwhile up to a higher marginal cost $\psi$. Proposition 2 extends to imperfect repair, with $C(r)$ and $T(r)$ replaced by $E[C_r]$ and $E[L_r]$ from (28), provided $E[L_r]$ is increasing in $r$; the decomposition (21) no longer applies because $\mu_r$ changes with $r$. In all nine cases, $\bar{m}_r$ increases with $r$ and $\psi$ is non-decreasing beyond $\hat{r}$, therefore $g$ is unimodal and the optimum is attained at the first-order threshold $\hat{r}$.

### 4.5.2 Sensitivity to repair effectiveness

The two repair parameters move $r^*$ in opposite directions: lowering $p_D$ with $p_F = 1$ raises $r^*$ from 12 to 14, while lowering $p_F$ with $p_D = 1$ lowers it sharply, from 12 to 4. The mechanism is carry-over, that is, the number of turbines that start the next cycle already degraded. At each intervention, the expected carry-over is $r(1 - p_F) + E[J_r](1 - p_D)$. The first term grows with $r$. Poor corrective maintenance therefore favors early intervention, which limits the number of failed turbines repaired per intervention. The second term shrinks for $r \geq 7$, because $E[J_r]$ declines (Table 2). Poor preventive maintenance therefore favors later intervention. Degraded turbines are then more likely to fail first and be restored by corrective maintenance, rather than receive a preventive repair that often does not succeed.

The cost penalty of imperfect repair is super-additive. Lowering $p_F$ to 0.6 alone raises $g^*$ by 15.0% and lowering $p_D$ to 0.6 alone raises it by 11.3%. Lowering both raises it by 38.9%, more than the 26.3% sum of the individual effects. Poor corrective repair creates degraded turbines, and poor preventive repair then fails to restore them at the next intervention. The minimum cost $g^*$ increases monotonically as either parameter decreases, while $r^*$ falls as $p_F$ decreases and rises as $p_D$ decreases because of the opposing mechanisms. Fig. 6 shows the resulting stepped surface.

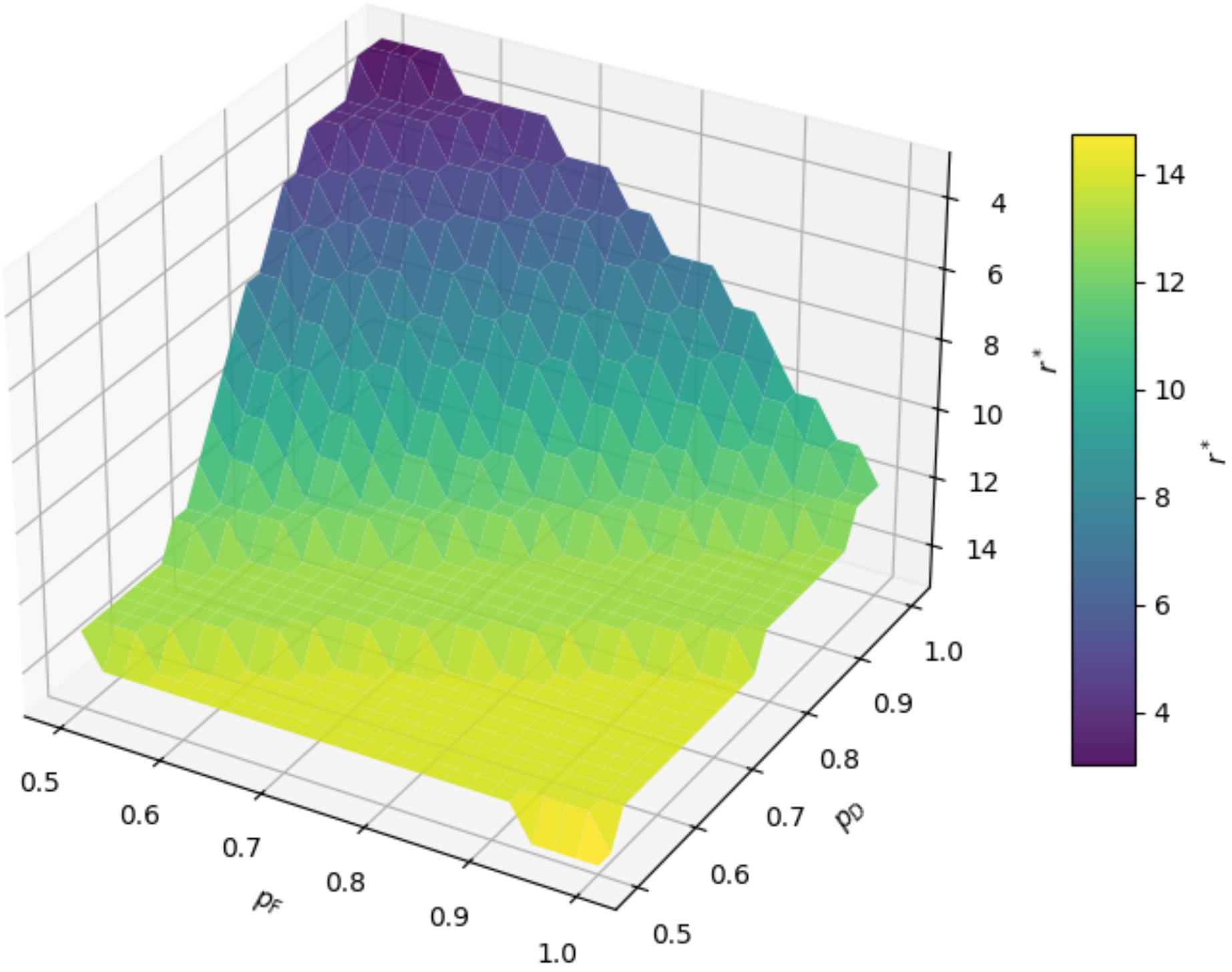

***Figure 6**: Optimal threshold $r^*$ as a function of repair effectiveness $p_F, p_D$*

## 5. Conclusion

This paper has developed an analytically tractable framework for condition-based maintenance of load-sharing $k$-out-of-$n$ systems with multi-state components. To the best of our knowledge, it is the first analytical model to combine four features: (i) gradual degradation and abrupt failure in three-state components; (ii) state-dependent load-sharing acceleration that couples the deterioration of surviving components; (iii) a production-shortfall cost that links maintenance to contractual demand; (iv) imperfect repair with state-dependent restart distributions. The joint evolution of failed and degraded component counts is modeled as a bivariate CTMC with power-law acceleration factors governed by three load-sensitivity exponents. Sojourn times within each condition state are exponential, but the resulting component lifetime is phase-type with an increasing failure rate (Proposition 1), so the model captures wear-out. For each threshold $r$, the expected cycle length, the expected operating cost per cycle and the triggering-state distribution are obtained from finite linear systems on the embedded jump chain. Because the chain is acyclic, these systems are solved exactly by a single backward recursion, and the long-run cost rate then follows from the renewal–reward theorem. Under imperfect repair, a binomial repair kernel induces a Markov chain on post-maintenance states. The cost rate becomes a $\mu_r$-weighted average of cycle characteristics, which reduces to the perfect-repair formula when $p_F = p_D = 1$. The analysis also yields structural results that hold beyond the numerical example. First, the sign of $(r + 1) - g(r)$ equals that of $\psi(r) - g(r)$, where $\psi(r)$ is the marginal cost rate of deferring maintenance by one additional failure (Proposition 2). This gives a sufficient condition for unimodality and a first-order rule for the optimal threshold: stop deferring once the marginal cost reaches the average. Second, the optimal threshold is non-increasing in load-sharing intensity under a verifiable increasing-differences condition (Proposition 3). Third, the long-run cost rate depends on the maintenance-duration distribution only through its mean, and whether a longer mean duration moves the threshold earlier or later depends on how the downtime cost rate compares with the optimal cost rate (Proposition 4). The numerical study of a 30-turbine wind farm under a power purchase agreement gives several practical findings. The cost rate is unimodal in every configuration tested, under both perfect and imperfect repair. The optimal threshold policy costs 1.6% less than the best periodic policy (2.3% at the highest demand), and the periodic policy still ends in system failure in 0.3% of cycles. Load sharing changes both the level and the location of the optimum. A model that ignores it underestimates the long-run cost rate by about 21% and recommends intervening later than is optimal. The resulting excess cost grows from 0.6% in the base case to 8.9% under strong load sharing. The threshold is governed mainly by the ratio of corrective to preventive cost, because this ratio prices the mix of preventive and corrective work. The threshold is largely insensitive to the setup cost and the shortfall penalty. Higher demand moves the optimal threshold sharply earlier. Failing to re-optimize when contracted demand rises can increase cost by up to 63%. Repair quality is a strong economic lever. The minimum cost rate rises by 16.3% when $p_F = p_D = 0.8$ and by 38.9% when $p_F = p_D = 0.6$. Corrective and preventive repair quality move the threshold in opposite directions, because each changes the number of degraded components carried into the next cycle: poor corrective repair favors earlier intervention, and poor preventive repair favors later intervention. The framework applies to engineering systems in which at least $k$ of $n$ components must be operational, the surviving components share load, and both gradual deterioration and abrupt failure occur. Examples include parallel pump stations, wind farms with output commitments, power feeder and transformer systems, and redundant computing or power-supply units. In each setting, the model provides a principled basis for: choosing the maintenance trigger; quantifying the cost of ignoring load sharing; assessing the economic value of better repair quality. Some extensions are left for future work. Modeling individual component deterioration would capture manufacturing tolerances and differential aging, at the cost of a larger state space. Continuous monitoring could be replaced by periodic inspection or by a POMDP formulation under noisy sensing, with the present model serving as the perfect-information benchmark. The repair-effectiveness parameters could be treated as uncertain and updated by Bayesian learning from observed repair outcomes. Maintenance decisions would then optimize cost and inference jointly.

# Appendix

**Proof of Proposition 1 (Increasing failure rate).** Let $P_0(t)$ and $P_1(t)$ be the probabilities of being healthy and degraded at time $t$. They satisfy $P_0' = -(\lambda_{01} + \lambda_{02})P_0$ and $P_1' = \lambda_{01}P_0 - \lambda_{12}P_1$. The hazard rate is

$$h = -\frac{(P_0 + P_1)'}{P_0 + P_1} = \frac{\lambda_{02}P_0 + \lambda_{12}P_1}{P_0 + P_1}$$

Differentiating $q = P_1/(P_0 + P_1)$ gives the differential equation for $q$ in Proposition 1. The right-hand side is positive for $0 \leq q < \min\{1, \lambda_{01}/(\lambda_{12} - \lambda_{02})\}$. Hence $q$ increases monotonically from 0 to that limit, and $h$ inherits the monotonicity. □

**Proof of Proposition 2 (Unimodality of the cost rate).**

(a) By direct computation, $g(r+1) - g(r) = [T(r)\Delta C(r) - C(r)\Delta T(r)]/[T(r)T(r+1)]$, which equals the stated expression.

(b) Part (a) is equivalent to

$$g(r+1) = \frac{T(r)\,g(r) + \Delta T(r)\,\psi(r)}{T(r+1)},$$

therefore $g(r+1)$ is a weighted average of $g(r)$ and $\psi(r)$.

- For $r < \hat{r}$, we have $\psi(r) < g(r)$, so $g(r+1) < g(r)$.
- At $\hat{r}$, $g(\hat{r}+1)$ lies between $g(\hat{r})$ and $\psi(\hat{r})$. Hence $g(\hat{r}+1) \leq \psi(\hat{r}) \leq \psi(\hat{r}+1)$, which gives $g(\hat{r}+2) \geq g(\hat{r}+1)$.
- Induction completes the argument. It uses the monotonicity of $\psi$ only from $\hat{r}$ onward.

(c) If $g(r+1) = g(r)$ for some $r \geq \hat{r}$, then $\psi(r) = g(r) = g(r+1) < \psi(r+1)$, so $g(r+2) > g(r+1)$. □

**Proof of Corollary 1 (Binary components).** With $\lambda_{01} = 0$, the layer with $r$ failures is the single state $(r, 0)$. It is left at rate

$$\nu(r,0) = (n-r)\,\lambda_{02}\,\phi_F(r,0) = \lambda_{02}\,n^{\gamma_F}(n-r)^{1-\gamma_F}.$$

Hence $\Delta T(r) = 1/\nu(r,0)$ , $\Delta C(r) = c(r,0)/\nu(r,0) + C_F$, and

$$\psi(r) = c(r,0) + C_F\,\nu(r,0)$$

The shortfall rate $c(r,0) = \alpha(D - (n-r)P_0)^+$ is non-decreasing in $r$. The exit rate $\nu(r,0)$ is non-decreasing in $r$ when $\gamma_F \geq 1$. Proposition 2(b) therefore applies. □

**Proof of Proposition 3 (Monotone threshold ordering).** For $r_1 < r_2$, $g_\gamma(r_2) - g_\gamma(r_1) = \sum_{r=r_1}^{r_2-1} \delta_\gamma(r)$ is non-decreasing in $\gamma$. Hence $g_\gamma(r)$ has increasing differences in $(r, \gamma)$, and the result follows from Topkis's monotonicity theorem applied to minimization (Topkis, 1998). □

**Proof of Proposition 4 (Effect of maintenance duration).** Under perfect repair: Part (a) is immediate from Eq. (32). For (b) and (c):

Dinkelbach's (1967) parametric reformulation shows that $r_M^*$ minimizes $C(r) - \theta\,T(r)$ with $\theta = g_M^*$, while $r^*$ minimizes the same function with $\theta = g^*$. Additionally, $g_M(r)$ is a weighted average of $g(r)$ and $c_d$, with weights $T(r)$ and $E[M]$. Hence $g_M^* > g^*$ when $c_d > g^*$ , $g_M^* < g^*$ when $c_d < g^*$, and $g_M^* = g^*$ when $c_d = g^*$.

$T(r)$ is strictly increasing in $r$, because a cycle under threshold $r + 1$ contains the cycle under threshold $r$. Therefore $C(r) - \theta T(r)$ has strictly decreasing differences in $(r, \theta)$, and its minimizer is non-decreasing in $\theta$ (Topkis, 1998). □

## Funding

The authors received no funding for this work